\documentclass[12pt]{article}

\usepackage{amsmath}
\usepackage{amssymb}
\usepackage{amsthm}
\usepackage{amsfonts}
\usepackage{mathrsfs}
\usepackage{mathtools}
\usepackage{thmtools}
\usepackage{stmaryrd}
\usepackage[dvipsnames]{xcolor}

\usepackage{relsize}
\usepackage{placeins}
\usepackage{bbm}
\usepackage{centernot}
\usepackage{caption}
\usepackage{float}

\usepackage{tikz}
\usepackage{tikz-cd}
\usetikzlibrary{decorations.pathmorphing}

\usepackage{tensor}

\usepackage{contour}
\contournumber{32}
\contourlength{0.027em}
\newcommand*{\bbb}[1]{{\color{white} \contour{black} {#1} } }

\usepackage{hyperref}

\usepackage[backend=biber, sorting=none]{biblatex}

\usepackage[utf8]{inputenc}

\setlength{\textheight}{645pt}
\setlength{\topmargin}{-20pt}
\setlength{\hoffset}{-30pt}
\setlength{\textwidth}{450pt}
\linespread{1.1}

\makeatletter
\newcommand*{\relrelbarsep}{.386ex}
\newcommand*{\relrelbar}{%
  \mathrel{%
    \mathpalette\@relrelbar\relrelbarsep
  }%
}
\newcommand*{\@relrelbar}[2]{%
  \raise#2\hbox to 0pt{$\m@th#1\relbar$\hss}%
  \lower#2\hbox{$\m@th#1\relbar$}%
}
\providecommand*{\rightrightarrowsfill@}{%
  \arrowfill@\relrelbar\relrelbar\rightrightarrows
}
\providecommand*{\leftleftarrowsfill@}{%
  \arrowfill@\leftleftarrows\relrelbar\relrelbar
}
\providecommand*{\xrightrightarrows}[2][]{%
  \ext@arrow 0359\rightrightarrowsfill@{#1}{#2}%
}
\providecommand*{\xleftleftarrows}[2][]{%
  \ext@arrow 3095\leftleftarrowsfill@{#1}{#2}%
}
\makeatother

\DeclareMathAlphabet{\mathpzc}{OT1}{pzc}{m}{it}

\newcommand{\nat}{\mathbb{N}}
\newcommand{\inte}{\mathbb{Z}}
\newcommand{\real}{\mathbb{R}}

\newcommand{\axiom}[1]{\textbf{(#1)}}
\newcommand{\defini}[1]{\textbf{#1}}

\newcommand{\dst}[1]{\displaystyle{#1}}

\newcommand{\wdt}[1]{\widetilde{#1}}
\newcommand{\wdh}[1]{\widehat{#1}}

\newcommand{\entry}{\, \cdot \,}

\newcommand{\del}{\partial}

\newcommand{\de}{\mathrm{d}}
\newcommand{\at}[2]{\left. #1 \right|_{#2}}
\newcommand{\conj}[1]{\overline{#1}}

\newcommand{\vesp}[1]{\mathbb{#1}}
\newcommand{\ring}[1]{\mathcal{#1}}
\newcommand{\mdl}[1]{\mathfrak{#1}}

\newcommand{\mani}[1]{\mathcal{#1}}

\newcommand{\inclu}{\mathbf{i}}

\DeclareMathOperator{\proj}{proj}

\DeclareMathOperator{\vol}{vol}

\newcommand{\func}[1]{\mathcal{#1}}

\newcommand{\Hom}[3]{\mathrm{Hom}_{#1} \! \left( #2 , #3 \right)}

\newcommand{\Aut}[2]{\mathrm{Aut}_{#1} \! \left( #2 \right)}

\DeclareMathOperator{\img}{img}

\DeclareMathOperator{\id}{id}

\newcommand{\catFun}[2]{\mathsf{Fun}\left( #1 , #2 \right)}
\newcommand{\catSet}{\mathsf{Set}}

\newcommand{\mono}{\hookrightarrow}

\newcommand{\op}{\mathrm{op}}

\newcommand{\zero}{\mathbf{0}}

\newcommand{\catene}[1]{\mathbf{n}_{\mathrm{Cat}}}

\newcommand{\Sect}[1]{\operatorname{\Gamma}_{#1}}

\newcommand{\csh}[2]{\underline{#1}_{#2}}

\newcommand{\catSMan}{\mathsf{SMan}}

\newcommand{\catSVB}[1]{\mathsf{SVB}_{#1}}

\newcommand{\osh}[1]{\mathcal{O}_{#1}}

\newcommand{\te}[2]{T_{#1}(#2)}

\newcommand{\cote}[2]{T^{*}_{#1}(#2)}

\newcommand{\nbun}[2]{N_{#1}(#2)}

\newcommand{\CS}[3]{\tensor{\Gamma}{^{#3}_{#1 #2}}}

\newcommand{\sht}[1]{\mathpzc{T}_{#1}}
\newcommand{\forma}[2]{\Omega_{#1}^{#2}}
\newcommand{\coho}[2]{H^{#2}(#1)}
\newcommand{\dRco}[2]{H_{\mathrm{dR}}^{#2}(#1)}

\newcommand{\dlie}[1]{\operatorname{\mathcal{L}}_{#1}}

\newcommand{\Pa}{\Pi}

\DeclareMathOperator{\sdim}{sdim}

\newcommand{\red}[1]{\wdt{#1}}
\newcommand{\Gr}[2]{\operatorname{Gr}_{#1}(#2)}

\DeclareMathOperator{\pari}{p}

\newcommand{\TA}[3]{\operatorname{\mathbbm{T}}_{#1}^{#2}(#3)}
\newcommand{\Sym}[3]{\operatorname{Sym}_{#1}^{#2}(#3)}
\newcommand{\Ext}[3]{\operatorname{\Lambda}_{#1}^{#2}(#3)}
\newcommand{\SSym}[3]{\operatorname{\mathbbm{S}}_{#1}^{#2}(#3)}
\newcommand{\SExt}[3]{\operatorname{\bbb{$\Lambda$}}_{#1}^{#2}(#3)}
\newcommand{\SSect}[1]{\operatorname{\bbb{$\Gamma$}}_{#1}}

\newcommand{\SHom}[4]{\mathbbm{Hom}_{#1}^{#2} \! ( #3 , #4 )}
\newcommand{\SEnd}[3]{\mathbbm{End}_{#1}^{#2} \! ( #3 )}

\newcommand{\shsDer}[4]{\underline{\mathbbm{Der}}_{#1}^{#2} \! ( #3 , #4 )}

\newcommand{\conn}[1]{\operatorname{\mathscr{A}}(#1)}

\newcommand{\spbrak}[2]{\llbracket #1 , #2 \rrbracket}

\newcommand{\cinf}{C^{\infty}}

\definecolor{roxim}{RGB}{227,222,247}

\definecolor{roxo}{RGB}{57,39,130}  
\definecolor{roxao}{RGB}{110,25,112} 
\definecolor{rosa}{RGB}{239,88,160} 

\declaretheorem[within=section,name=Theorem]{theo}
\declaretheorem[within=section,name=Proposition]{prop}
\declaretheorem[within=section,name=Corollary]{coro}

\declaretheorem[within=section,name=Remark,style=definition,qed=$\blacklozenge$]{nb}

\title{On the Exponential Map for Supermanifolds, Tubular Neighborhoods and Batchelor's Theorem}
\author{Yuri Conrado da Silva}

\begin{document}

\begin{titlepage}

\begin{center}
	{\LARGE On the Exponential Map for Supermanifolds, Tubular Neighborhoods and Batchelor's Theorem} \par
	\vspace*{30pt}
	{\large Yuri Conrado da Silva\footnotemark{} }\par 
	{\textit{Universidade Federal do Rio de Janeiro} (UFRJ)}\par
	\vspace*{10pt}
	{\today}
\end{center}

\vspace*{10pt}

\begin{abstract}
In this paper, we first develop the construction of exponentials and tubular neighborhoods for supermanifolds with a given affine connection. We then provide two applications: a geometric proof of Batchelor's Theorem and a supergeometric version of the Lagrangian tubular neighborhood theorem. In the Batchelor's case, we follow an idea suggested by Koszul to show that the desired isomorphism can be constructed as a tubular neighborhood around the body of the supermanifold. This geometric approach also allows us to obtain novel equivariant versions of the results.
\end{abstract}

\footnotetext{Email: \href{mailto:yuri.conrado1764@gmail.com}{yuri.conrado1764@gmail.com}}

\tableofcontents

\end{titlepage}

\section{Introduction}

Supergeometry is a well-known generalization of ordinary geometry which incorporates anti-commuting coordinates. It has been motivated by fermionic degrees of freedom in physics and has found multiple applications in both mathematical physics and pure math, ranging from the description of supersymmetry (\cite{schwarzGeometryBatalinVilkoviskyQuantization1993}, \cite{cattaneoPathIntegralApproach2000}), representation theory (\cite{varadarajanSupersymmetryMathematiciansIntroduction2004}, \cite{kacLieSuperalgebras1977}), moduli spaces to characteristic classes (\cite{mathaiSuperconnectionsThomClasses1986}). In this paper, we study the construction of tubular neighborhoods for supermanifolds and provide a geometric unifying framework on some fundamental results.

Let us recall that a supermanifold can be defined as a super-ringed space locally isomorphic to $\Pa \mani{E}$ for some vector bundle $\mani{E}$. Batchelor's theorem says that every smooth supermanifold can be globally identified with some $\Pa \mani{E}$ in a non-natural way.

\begin{theo}[Batchelor's] \label{theo-batchelors}
Any smooth supermanifold $\mani{M}$ is diffeomorphic to $\Pa \mani{E}$ for some vector bundle $\mani{E}$ over its body $\red{\mani{M}}$.
\end{theo}

The original proof Batchelor gave in \cite{batchelorStructureSupermanifolds} uses cohomological arguments to get the existence of such isomorphisms. In section 2 of \cite{nojaGeometryFormsSupermanifolds2023}, it is given a detailed explanation of how the existence of such isomorphisms relate to cohomological obstructions of the sheaf of super functions of a general supermanifold (real smooth, real analytic or holomorphic), and why these obstructions vanish for (real) smooth supermanifolds.

On the other hand, Koszul (in \cite{koszulConnectionsSplittingsSupermanifolds1994}) suggests a geometric approach to proving Batchelor's theorem using a connection. Although he uses a connection in his proof, his proof does not follow the suggestion, being completely algebraic in nature. The present text originally started as an attempt to expand on Koszul's suggestion, arriving at a geometric proof of Batchelor's theorem using the exponential map induced by a connection.

We note that our approach is built by direct translation of concepts in ordinary differential geometry to supergeometry. Although this seems natural, it is rather surprising that (to the best of our knowledge) these concepts are not found in the supergeometry literature in such way and Koszul's suggestion goes as far as we've encountered. As we shall see, the geometric approach also allows us to extend the scope of the results.

The idea is the following: let $\mani{M}$ be an ordinary manifold with a submanifold $\mani{X}$. The normal bundle $\nbun{}{\mani{X}} = \te{}{\mani{M}}|_{\mani{X}}/\te{}{\mani{X}}$ can be embedded as a complement to $\te{}{\mani{X}}$ inside $\te{}{\mani{M}}|_{\mani{X}}$. Given a connection $\nabla$ on $\mani{M}$, the exponential map $\exp_{\nabla} : \mani{U}_{\mani{M}}^{\nabla} \to \mani{M}$ is defined on an open $\mani{U}_{\mani{M}}^{\nabla} \subseteq \te{}{\mani{M}}$ containing the zero section $0_{\mani{M}} \subseteq \te{}{\mani{M}}$. The exponential map sends an open neighborhood of the zero section $0_{\mani{X}}$ inside $\nbun{}{\mani{X}} \cap \mani{U}_{\mani{M}}^{\nabla}$ diffeomorphically to an open neighborhood of $\mani{X}$ inside $\mani{M}$. If instead we are working with supermanifolds, all the geometric concepts can be translated, with the special property that the geodesic flow along odd directions have no time restrictions. In particular, taking $\mani{X}$ to be the body of $\mani{M}$ (the even directions), then $\nbun{}{\mani{X}}$ only has odd fibers, so the tubular neighborhood is total and global around the body. In this paper, we thus develop the general construction of exponentials and tubular neighborhoods for supermanifolds, and then apply it to obtain structural results such as Batchelor's theorem (Corollary \ref{theo-batchelor-connec}), as just described. We also use the geometric approach to obtain new results including a $\mani{G}$-equivariant version of Batchelor's theorem (Theo. \ref{theo-equi-batchelor}) and an unified Lagrangian Tubular Neighborhood theorem (Theo. \ref{theo-lag-neigh}).

In Section \ref{sect-exp-tub} we give a basic review of the theory of connections on supermanifolds, give a definition of the exponential morphism induced by a connection and use it to prove the existence of tubular neighborhoods around general sub-supermanifolds. At the end of the section, we introduce Lie group actions on supermanifolds and redevelop the previous results in the equivariant context. In Section \ref{sect-aplications}, we reinterpret Theo. \ref{theo-batchelors} as the existence of a particular kind of tubular neighborhood, which leads to an alternative proof of the classical Batchelor's theorem and a new equivariant version. We provide further applications of the preceding results to get a supergeometric version of Darboux-Moser-Weinstein theorem (\ref{theo-d-m-w}) and Weinstein's Lagrangian neighborhood theorem (\ref{theo-lag-neigh}), which incorporates both the even and odd symplectic cases at once. This is presented in the last Section \ref{subsec-lagrangian-neigh}.

Finally, let us comment on results related to the present work. In \cite{camposKoszulTypeSplittingTheorem2026}, the authors generalize Koszul's splitting theorem to general Ehresmann connections on complex supermanifolds, obtaining formal exponential maps that arise from the linearization of infinite jet spaces. Since Koszul's splitting theorem is a reformulation of Batchelor's, they obtain another proof of Batchelor's theorem using a formal supergeometric approach.

In \cite{cuecaDeformationsLagrangianNQsubmanifolds2024} a $\nat$-graded version of tubular neighborhoods, Darboux-Moser-Weinstein theorem and Weinstein's Lagrangian neighborhood theorem can be found, with arguments that rely on the $\nat$-graded structures. The authors then apply these concepts to relate the deformation theory of Lagrangian submanifolds to $L_{\infty}$ algebras and higher symplectic geometry. Although the results in \cite{cuecaDeformationsLagrangianNQsubmanifolds2024} are analogous to ours, the steps in proving then differ in essence, since the super geometric arguments only see the $\inte_{2}$-grading and do not necessarily preserve polynomial expressions.

In section 4.2 of \cite{merkulovExtendedModuliSpace2000}, the author defines tubular neighborhoods for odd cotangent bundles.

In \cite{rothsteinStructureSupersymplecticSupermanifolds1991} a symplectic version of Batchelor's theorem is obtained for even symplectic supermanifolds, while in \cite{schwarzGeometryBatalinVilkoviskyQuantization1993} the analogous is developed for odd symplectic supermanifolds. Both lead to separate proofs of Weinstein's Lagrangian neighborhood theorem for the even and odd cases. Our approach unifies the proof of even and odd symplectic supermanifolds while also avoiding the explicit use the classical Batchelor's theorem.

\section{Connections, Exponentials and Tubular Neighborhoods} \label{sect-exp-tub}

This section is divided in the following way:
\begin{itemize}
	\item in \ref{subsec-supergeo} we give a short review about supermanifolds and fix notations;
	\item in \ref{subsec-connections} we give a basic review of the theory of connections on a supermanifold;
	\item in \ref{subsec-metrics}, we define metrics on supermanifolds and state that the Levi-Civita connection exists in this super setting, following the results found in \cite{blagaRIEMANNIANCONNECTIONSSUPERMANIFOLDS} and \cite{garnierGeodesicFlowRiemannian2012}. This is not inherently related to rest of the text and we present these results simply to have familiar way to prove the existence of connections;
	\item in \ref{subsec-geodesics} we give an exposition about flows of even vector fields on supermanifolds, following the results in \cite{garnierIntegrationVectorFields2013}. We then use these results to relate time-dependent vector fields with isotopies and to state the geodesic equation on a supermanifold as a differential equation on its tangent bundle. We use the concept of geodesic super-curves parametrized by an arbitrary supermanifold $\mani{S}$, found in \cite{garnierGeodesicFlowRiemannian2012}. The existence and uniqueness of geodesics for a connection $\nabla$ is equivalent to the existence and uniqueness of flows for the corresponding geodesic super-spray. This approach is different but related to the one found in \cite{garnierGeodesicFlowRiemannian2012}. For details about super-sprays we refer to \cite{esrafilianNonlinearConnectionsSupersprays2004};
	\item in \ref{subsec-exp-morphism} we use the geodesic flow to define the exponential morphism $\exp_{\nabla}$ associated with a connection $\nabla$ on a supermanifold $\mani{M}$. We use basic categorical aspects of supermanifolds and the properties of the geodesic flow to define $\exp_{\nabla}$ analogously to the exponential map in ordinary differential geometry. We then show that its derivative at the zero section is the sum map on the tangent bundle, as in ordinary differential geometry. Our definition is closely related to the one found in \cite{garnierGeodesicFlowRiemannian2012};
	\item in \ref{subsec-tubular-neigh} we translate the definition of tubular neighborhoods to the super geometric context and use the exponential morphism to adapt the usual geometric arguments and prove the existence of such tubular neighborhoods.
	\item in \ref{subsec-equivariant} we define the action of a Lie group $\mani{G}$ on supermanifolds and develop the previous results in the $\mani{G}$-equivariant context.
\end{itemize}

\subsection{Basic definitions and notations} \label{subsec-supergeo}

Let $\ring{R}$ be a supercommutative super ring and $\mdl{V}$ and $\mdl{W}$ be super-$\ring{R}$-modules. We denote by
\begin{itemize}
	\item $\SHom{\ring{R}}{}{\mdl{V}}{\mdl{W}} = \SHom{\ring{R}}{\bar{0}}{\mdl{V}}{\mdl{W}} \oplus \SHom{\ring{R}}{\bar{1}}{\mdl{V}}{\mdl{W}}$ the super-$\ring{R}$-module of super linear maps from $\mdl{V}$ to $\mdl{W}$, which is the inner hom in the category of super-$\ring{R}$-modules;
	\item $\SEnd{\ring{R}}{}{\mdl{V}} = \SEnd{\ring{R}}{\bar{0}}{\mdl{V}} \oplus \SEnd{\ring{R}}{\bar{1}}{\mdl{V}}$ for the super-$\ring{R}$-module of endomorphisms of $\mdl{V}$.
\end{itemize}

Given a super-$\ring{R}$-module $\mdl{V}$ we denote by $\Pa \mdl{V}$ its parity shifted module, where $(\Pa \mdl{V})_{i} = \mdl{V}_{i+1}$, $i \in \inte_{2}$. We denote by 
\begin{itemize}
	\item $\SSym{\ring{R}}{}{\mdl{V}}$ the supersymmetric algebra of $\mdl{V}$;
	\item $\SExt{\ring{R}}{}{\mdl{V}}$ the super anti-symmetric algebra of $\mdl{V}$.
\end{itemize}
Both can realized as quotients of the super tensor algebra $\TA{\ring{R}}{}{\mdl{V}}$: fixing $\varepsilon \in \{0,1\}$, consider the graded ideal $\mdl{I}_{\varepsilon} \subseteq \TA{\ring{R}}{}{\mdl{V}}$ generated by the elements
\begin{align} \label{eq-super-sym-antisym}
	v_{1} \otimes v_{2} - (-1)^{\varepsilon} (-1)^{\pari(v_{1})\pari(v_{2})} v_{2} \otimes v_{1}
\end{align}
for homogeneous $v_{1},v_{2} \in \mdl{V}$. Then $\SSym{\ring{R}}{}{\mdl{V}} = \TA{\ring{R}}{}{\mdl{V}}/\mdl{I}_{0}$ and $\SExt{\ring{R}}{}{\mdl{V}} = \TA{\ring{R}}{}{\mdl{V}}/\mdl{I}_{1}$. As super-$\ring{R}$-modules, there is a natural isomorphism $\SExt{\ring{R}}{}{\mdl{V}} \simeq \SSym{\ring{R}}{}{\Pa \mdl{V}}$, however this is \textit{not} an isomorphism of super algebras. For example, if $v_{1} \in \mdl{V}_{\bar{0}}$ and $v_{2} \in \mdl{V}_{\bar{1}}$, then $v_{1}v_{2} = - v_{2} v_{1}$ in $\SExt{\ring{R}}{}{\mdl{V}}$, while $v_{1} v_{2} = v_{2} v_{1}$ in $\SSym{\ring{R}}{}{\Pa \mdl{V}}$.

A \defini{super-ringed space} (SRS for short) is a pair $X=(|X|,\osh{X})$ where $|X|$ is a topological space and $\osh{X}$ is a sheaf of $\inte_{2}$-graded supercommutative algebras over $|X|$. The space $|X|$ is called the \defini{body} of $X$. A \defini{locally super-ringed space} (LSRS for short) is a super-ringed space $X$ such that the stalk super algebras $\osh{X,x}$ are local supercommutative super-rings, for all $x \in |X|$.

If $Y$ is another LSRS, we define a morphism $\varphi : X \to Y$ as a pair $\varphi=(|\varphi|,\varphi^{\sharp})$, where $|\varphi| : |X| \to |Y|$ is a continuous map and $\varphi^{\sharp} : \osh{Y} \to \osh{X}$ is a $|\varphi|$-morphism of sheaves of super algebras such that the induced morphisms on stalks are local.\footnote{By a $|\varphi|$-morphism of sheaves of super algebras we mean a collection of super algebra morphisms $\varphi^{\sharp}_{V,U} : \osh{Y}(V) \to \osh{X}(U)$ for all opens $V \subseteq |Y|$, $U \subseteq |\varphi|^{-1}(V) \subseteq |X|$, that is compatible with restrictions. This has equivalent descriptions as morphisms of sheaves of algebras over $|X|$ or over $|Y|$. That is, a morphism $\varphi^{\sharp} : \osh{Y} \to |\varphi|_{*}\osh{X}$ over $|Y|$, or a morphism $\varphi^{\sharp} : |\varphi|^{-1}\osh{Y} \to \osh{X}$ over $|X|$.}

For any LSRS $X$ there is a special sheaf of super ideals $\mdl{J}_{X} \subseteq \osh{X}$, called the \defini{odd ideal}, that is generated by the odd elements in $(\osh{X})_{\bar{1}}$. There is a canonical exact sequence
\[ \begin{tikzcd} \label{eq-canonical-ex-seq}
	0 \arrow{rr}{} && \mdl{J}_{X} \arrow[hook]{rr}{} && \osh{X} \arrow[two heads]{rr}{\dst{\varepsilon}} && \osh{X}/\mdl{J}_{X} \arrow{rr}{} && 0
\end{tikzcd} \]
where $\osh{X}/\mdl{J}_{X}$ is a sheaf of commutative algebras over $|X|$, called \defini{sheaf of reduced algebras} of $\osh{X}$. We define the \defini{reduced space} $\red{X}:=(|X|,\osh{X}/\mdl{J}_{X})$ of $X$, in such way that the projection $\varepsilon$ defines an embedding morphism $\inclu_{\red{X}} : \red{X} \mono X$ by $\inclu_{\red{X}} = (\id_{|X|},\varepsilon)$.

Given a finite-dimensional super vector space $\vesp{V} = \vesp{V}_{\bar{0}} \oplus \vesp{V}_{\bar{1}}$ we define the LSRS $(\vesp{V}_{\bar{0}},\cinf_{\vesp{V}})$ with the sheaf 
\begin{align*}
	\cinf_{\vesp{V}}(U) := \cinf(U) \otimes_{\real} \Ext{\real}{}{\vesp{V}_{\bar{1}}^{*}}, \quad \forall U \subseteq \vesp{V}_{\bar{0}} \text{ open},
\end{align*}
and identify $\vesp{V}$ with this LSRS. In particular, we have the \defini{euclidean super spaces} $\real^{m|n} = \real^{m}[\bar{0}] \oplus \real^{n}[\bar{1}]$. A \defini{supermanifold} $\mani{M}$ is a LSRS that is locally isomorphic to some finite dimensional super vector space $\vesp{V}$. We denote $\sdim \mani{M} = m|n$ where $m$ (resp. $n$) is the number of even (resp. odd) dimensions of the local model super space. Then the reduced space $\red{\mani{M}}$ is locally isomorphic to $\real^{m|0}=\real^{m}$ for some fixed $m \in \nat$, i.e., the reduced space $\red{\mani{M}}$ is the ringed space definition of a manifold structure on the body $|\mani{M}|$. In light of this, for a supermanifold $\mani{M}$ we call $\red{\mani{M}}$ its \defini{reduced manifold}.

Let $\mani{M}$ be a supermanifold. By definition, each $x \in |\mani{M}|$ has some open neighborhood $U$ and some isomorphism of SRS $q : \mani{M}|_{U} \to \real^{m|n}|_{U'}$. Such an isomorphism is called a \defini{chart} of $\mani{M}$ around $x$. The chart $q$ is uniquely defined by its \defini{coordinate super functions}
\begin{align*}
	x^{i} := q^{\sharp}(t^{i}) \quad \text{ and } \quad \theta^{j} := q^{\sharp}(\tau^{j})
\end{align*}
where $t^{1},\dots,t^{m} : \real^{m} \to \real$ are the euclidean coordinate functions and $\tau^{1},\dots,\tau^{n}$ are the generators of $\Ext{\real}{}{(\real^{n})^{*}}$, and we write $q=(x|\theta)$ to indicate what symbols we'll be used to denote the coordinates of a chart. We can also write $(q^{1},\dots,q^{m+n})=(x^{1},\dots,x^{m}|\theta^{1},\dots,\theta^{n})$ if we want to write the coordinates without separating even and odd. Similarly to ordinary geometry, most constructions arising from supermanifolds can be expressed using coordinates.

Write $\sdim \mani{M} = m|n$. An \defini{$(r|s)$-superdimensional sub-supermanifold} $\mani{X} \subseteq \mani{M}$ is a subset $|\mani{X}| \subseteq |\mani{M}|$ with a quotient sheaf $\osh{\mani{X}} = \inclu_{|\mani{X}|}^{-1}(\osh{\mani{M}}/\mdl{I}_{\mdl{X}})$ where the sheaf of ideals $\mdl{I}_{\mani{X}}$ is locally generated by equations $x^{i} = 0$ and $\theta^{j} = 0$ for $r < i \leq m$ and $s < j \leq n$ on some chart $(x|\theta)$ of $\mani{M}$.

A \defini{super vector bundle} $\pi : \mani{E} \to \mani{M}$ is simply a vector bundle object in the category of supermanifolds. This implies the usual local triviality condition and relation to C\v{e}ch cocycles. There is an equivalence between super vector bundles over $\mani{M}$ and locally free finite dimensional $\osh{\mani{M}}$-modules that is analogous to the Serre-Swan theorem.

For a supermanifold $\mani{M}$ we have the following natural sheaves/bundles:
\begin{itemize}
	\item the \defini{tangent sheaf} $\sht{\mani{M}} := \shsDer{\real}{}{\osh{\mani{M}}}{\osh{\mani{M}}}$, whose sections are called \defini{vector fields} on $\mani{M}$, and gives rise to the \defini{tangent bundle} $\te{}{\mani{M}} \to \mani{M}$. Given a chart $q=(x|\theta)$ on $\mani{M}|_{U}$ there is an induced chart on $\te{}{\mani{M}}|_{\te{}{U}}$ which we denote by $(q,\dot{q})=(x,\dot{x}|\theta,\dot{\theta})$;
	\item the \defini{cotangent sheaf} $\sht{\mani{M}}^{\vee} := \SHom{\osh{\mani{M}}}{}{\sht{\mani{M}}}{\osh{\mani{M}}}$, which corresponds to the \defini{cotangent bundle} $\cote{}{\mani{M}}$, with coordinates $(q,\bar{q})=(x,\bar{x}|\theta,\bar{\theta})$.
\end{itemize}
Given a morphism of supermanifolds $\varphi : \mani{M} \to \mani{N}$ we have the sheaf of derivations $\sht{\mani{M}}^{\varphi} := \shsDer{\real}{}{|\varphi|^{-1}\osh{\mani{N}}}{\osh{\mani{M}}}$, corresponding to the algebra structure $\varphi^{\sharp} : |\varphi|^{-1}\osh{\mani{N}} \to \osh{\mani{M}}$. The sections of $\sht{\mani{M}}^{\varphi}$ are called \defini{vector fields over $\varphi$}. The tangent map of $\varphi$ is defined by $\sht{}(\varphi) : \sht{\mani{M}} \to \sht{\mani{M}}^{\varphi} : X \mapsto X \circ \varphi^{\sharp}$. On the bundle-module correspondence, $\sht{\mani{M}}^{\varphi}$ and $\sht{}(\varphi)$ correspond to the pullback bundle $\varphi^{*}\te{}{\mani{N}}$ and the tangent morphism $\te{}{\varphi} : \te{}{\mani{M}} \to \varphi^{*}\te{}{\mani{N}}$, respectively.

\subsection{Connections} \label{subsec-connections}

Let $\mani{M}$ be a supermanifold and $\mdl{V}$ a super-$\osh{\mani{M}}$-module. A \defini{connection} on $\mdl{V}$ is an even $\real$-bilinear natural transformation $\nabla : \sht{\mani{M}} \times \mdl{V} \to \mdl{V}$, which we write as $(X,v) \mapsto \nabla_{X} v$, such that
\begin{itemize}
	\item[ ] \axiom{C1} $\nabla_{(fX)} v = f \nabla_{X} v$;
	\item[ ] \axiom{C2} $\nabla_{X}(fv) = (Xf) v + (-1)^{\pari(X)\pari(f)} f \nabla_{X} v$
\end{itemize}
for every $X \in \sht{\mani{M}}(U)$, $f \in \osh{\mani{M}}(U)$, $v \in \mdl{V}(U)$ on every open $U \subseteq |\mani{M}|$. This is equivalent to an even $\real$-linear sheaf morphism $\de{}_{\nabla} : \mdl{V} \to \sht{\mani{M}}^{*} \otimes_{\osh{\mani{M}}} \mdl{V}$ satisfying
\begin{align*}
	\de{}_{\nabla}(fv) = \de{f} \otimes v + f \de{}_{\nabla} v.
\end{align*}
We recover $\nabla_{X}v$ by contraction
\begin{align*}
	\sht{\mani{M}} \otimes_{\osh{\mani{M}}} \sht{\mani{M}}^{*} \otimes_{\osh{\mani{M}}} \mdl{V} \to \mdl{V} : (X,\nu,v) \mapsto (-1)^{\pari(X) \pari(\nu)} \nu(X) v
\end{align*}
and remembering $\de{f} (X)=(-1)^{\pari(f)\pari(X)} Xf$. A \defini{connection on $\mani{M}$} is simply a connection on $\sht{\mani{M}}$.

Let $\mani{M}$ be a supermanifold, $\mdl{V}$ be a locally free super-$\osh{\mani{M}}$-module of finite rank $r|s$ and $\nabla$ a connection on $\mdl{V}$. Given a chart $q=(x|\theta) : \mani{M}|_{U} \to \real^{m|n}$ we have a local base $\del_{x^{1}},\dots,\del_{x^{m}}|\del_{\theta^{1}},\dots,\del_{\theta^{n}}$ of $\sht{\mani{M}}$ on $U$. Possibly shrinking $U$, we can find a local base $u_{1},\dots,u_{r+s}$ of $\mdl{V}$ on $U$. This means that $\nabla_{\del_{q^{i}}} \del_{q^{j}} \in \mdl{V}(U)$, so there are unique $\CS{i}{j}{k} \in \osh{\mani{M}}(U)$ such that
\begin{align*}
	\nabla_{\del_{q^{i}}} u_{j} = \sum_{k=1}^{p+q} \CS{i}{j}{k} u_{k}
\end{align*}
with parities $\pari(\CS{i}{j}{k})=\pari(q^{i}) + \pari(u_{j}) + \pari(u_{k})$. These are called the \defini{Christoffel symbols} of $\nabla$. We can express the connection locally using the Christoffel symbols by
\begin{align} \label{eq-conec-CS-formula}
	\nabla_{X} V = \sum_{i=1}^{m+n} \sum_{k=1}^{r+s} \left(  X^{i} (\del_{q^{i}} V^{k}) + \sum_{j,k=1}^{r+s} (-1)^{\pari(q^{i}) \pari(V^{j})} X^{i} V^{j} \CS{i}{j}{k} \right) u_{k}
\end{align}
where $X=\sum_{i=1}^{m+n} X^{i} \del_{q^{i}}$ and $V=\sum_{k=1}^{r+s} V^{k} u_{k}$. Notice that a connection on $\mani{M}$ induces a unique connection $\red{\nabla}$ on the reduced manifold $\red{\mani{M}}$ with the reduced even Christoffel symbols $\varepsilon(\CS{i}{j}{k})$ on the reduced charts.

Given a supermanifold $\mani{M}$ and a super-$\osh{\mani{M}}$-module we denote the set all connections on $\mdl{V}$ by $\conn{\mdl{V}}$, and $\conn{\mani{M}}:=\conn{\sht{\mani{M}}}$.

\begin{prop} \label{prop-existence-connections}
For every supermanifold $\mani{M}$ and every locally free super-$\osh{\mani{M}}$-module $\mdl{V}$ of finite rank, $\conn{\mdl{V}} \neq \varnothing$ and it is an affine space with space of displacements $\SHom{\osh{\mani{M}}}{\bar{0}}{\sht{\mani{M}}}{\SEnd{\osh{\mani{M}}}{\bar{0}}{\mdl{V}}}$.
\end{prop}

Since this is standard, let us sketch the arguments of the proof. The non-emptyness of $\conn{\mdl{V}}$ ultimately comes from the fact that supermanifolds admit partitions of unity, lifted from the reduced manifold. The proof can be obtained by gluing Christoffel symbols using a partition of unity.

The affine structure of $\conn{\mdl{V}}$ is obtained by two simple observations. First, given $\nabla^{1},\nabla^{2} \in \conn{\mdl{V}}$ the map $\nabla^{1}-\nabla^{2} : \sht{\mani{M}} \times \mdl{V} \to \mdl{V}$ defined by $(X,v) \mapsto \nabla^{1}_{X}v - \nabla^{2}_{X}v$ is an even $\osh{\mani{M}}$-bilinear map, so it can be seen as an element of $\SHom{\osh{\mani{M}}}{\bar{0}}{\sht{\mani{M}}}{\SEnd{\osh{\mani{M}}}{\bar{0}}{\mdl{V}}}$. Conversely, given $\nabla \in \conn{\mdl{V}}$ and $A \in \SHom{\osh{\mani{M}}}{\bar{0}}{\sht{\mani{M}}}{\SEnd{\osh{\mani{M}}}{\bar{0}}{\mdl{V}}}$, the map $\nabla + A : \sht{\mani{M}} \times \mdl{V} \to \mdl{V}$ given by $(X,v) \mapsto \nabla_{X}v + A_{X}(v)$ is a connection on $\mdl{V}$.

\begin{prop}[Prop. 2.15 in \cite{garnierGeodesicFlowRiemannian2012}]
Let $\varphi : \mani{M} \to \mani{N}$ be a morphism of supermanifolds. Given a connection $\nabla$ on $\mani{N}$, there is a unique connection $\varphi^{*}\nabla$ on $\sht{\mani{M}}^{\varphi}$ such that the diagram
\[ \begin{tikzcd}
	{|\varphi|}^{-1}\sht{\mani{N}} \arrow{rr}{\dst{|\varphi|^{-1}\nabla}} \arrow{dd}[swap]{\dst{\varphi^{\sharp} \circ (\entry)}} & & {|\varphi|}^{-1}\sht{\mani{N}}^{*} \otimes_{|\varphi|^{-1}\osh{\mani{N}}} {|\varphi|}^{-1}\sht{\mani{N}} \arrow{dd}{\dst{\varphi^{*} \otimes ( \varphi^{\sharp} \circ \entry )}} \\
	 & & \\
	\sht{\mani{M}}^{\varphi} \arrow{rr}{\dst{\varphi^{*}\nabla}} & & \sht{\mani{M}}^{*} \otimes_{\osh{\mani{M}}} \sht{\mani{M}}^{\varphi}
\end{tikzcd} \]
commutes.
\end{prop}

The connection $\varphi^{*}\nabla$ is called \defini{pullback of $\nabla$ along $\varphi$}. In particular, for the natural inclusion $\inclu : \red{\mani{M}} \mono \mani{M}$ we have that $\inclu^{*}\nabla=\red{\nabla}$ is the reduced connection.

\subsection{Metrics and the Levi-Civita Connection} \label{subsec-metrics}

Let $\mani{M}$ be a supermanifold. A \defini{Riemannian metric} on $\mani{M}$ is a homogeneous super-$\osh{\mani{M}}$-bilinear map $g : \sht{\mani{M}} \times \sht{\mani{M}} \to \osh{\mani{M}}$ that is
\begin{itemize}
	\item[ ] \axiom{super-symmetric} $g(X,Y) = (-1)^{\pari(X)\pari(Y)} g(Y,X)$;
	\item[ ] \axiom{non-degenerate} the map $g^{\#} : \sht{\mani{M}} \to \sht{\mani{M}}^{*}: X \mapsto (-1)^{\pari(g)\pari(X)} g(X,\entry)$ is an isomorphism.
\end{itemize}
This definition implies that $g$ is determined by an homogeneous element of $\SSym{\osh{\mani{M}}}{2}{\sht{\mani{M}}^{*}}$. A metric $g$ is \defini{even} or \defini{odd} accordingly to its parity in $\SSym{\osh{\mani{M}}}{2}{\sht{\mani{M}}^{*}}$.

A metric $g$ on $\mani{M}$ induces a tensor $\red{g}$ on $\red{\mani{M}}$. If $g$ is even, $\red{g}$ is a pseudo-Riemannian metric on $\red{\mani{M}}$ (bilinear symmetric and non-degenerate). If $g$ is odd then $\red{g}$ is a pairing $\te{}{\red{\mani{M}}} \times \mani{E} \to \real$, where $\mani{E}=(\te{}{\mani{M}}|_{\red{\mani{M}}})_{\bar{1}}$.

\begin{prop} \label{prop-existence-metrics}
Every supermanifold admits even and odd Riemannian metrics.
\end{prop}

This comes from the fact that supermanifolds admit partitions of unity, allowing to glue metrics defined on charts.

Let $\mani{M}$ be a supermanifold and $\nabla$ a connection on it. The \defini{torsion} of $\nabla$ is the super-$\osh{\mani{M}}$-bilinear map $T_{\nabla} : \sht{\mani{M}} \times \sht{\mani{M}} \to \sht{\mani{M}}$ given by
\begin{align*}
	T_{\nabla}(X,Y) := \nabla_{X}Y - (-1)^{\pari(X) \pari(Y)} \nabla_{Y} X - \spbrak{X}{Y}.
\end{align*}
We say the connection $\nabla$ is \defini{symmetric} if $T_{\nabla}=0$.

Now, given a metric $g$ on $\mani{M}$, we say that $\nabla$ is \defini{compatible with} $g$ if $\nabla g=0$, where $\nabla g : \sht{\mani{M}} \times \sht{\mani{M}} \times \sht{\mani{M}} \to \osh{\mani{M}}$ is defined as
\begin{align*}
	(\nabla g)(X,Y,Z) := g(\nabla_{X} Y,Z) - (-1)^{\pari(X)\pari(g)} Xg(Y,Z) + (-1)^{\pari(X)\pari(Y)} g(Y,\nabla_{X}Z).
\end{align*}

\begin{prop}[Theo. 1 in \cite{blagaRIEMANNIANCONNECTIONSSUPERMANIFOLDS}] \label{prop-existence-LC}
For any supermanifold $\mani{M}$ and any homogeneous Riemannian metric $g$ on it, there exists a unique symmetric connection $\nabla^{g}$ compatible with $g$.
\end{prop}

This connection $\nabla^{g}$ is called the \defini{Levi-Civita connection} of $g$. If $g$ is even, then the reduced connection $\red{\nabla^{g}}$ is equal to the Levi-Civita connection of $\red{g}$ on $\red{\mani{M}}$. A explicit formula for the Levi-Civita connection can be found in \cite{blagaRIEMANNIANCONNECTIONSSUPERMANIFOLDS}:
\begin{align*}
	g(\nabla^{g}_{X} Y ,Z) = \frac{1}{2} \Big[ & (-1)^{\pari(X)\pari(g)} X g(Y,Z) + (-1)^{\pari(X)(\pari(Y)+\pari(Z))+ \pari(Y) \pari(g)} Y g(Z,X) + \\
	& -(-1)^{\pari(Z)(\pari(X)+ \pari(Y)) + \pari(Z) \pari(g)} Zg(X,Y) + g(\spbrak{X}{Y},Z) +\\
	& -(-1)^{\pari(X)(\pari(Y)+\pari(Z))} g(\spbrak{Y}{Z},X) + (-1)^{\pari(Z)(\pari(X)+\pari(Y))} g(\spbrak{Z}{X},Y) \Big].
\end{align*}

\subsection{Geodesics} \label{subsec-geodesics}

Here we discuss geodesics for a connection thinking of the corresponding spray flow.

\subsubsection{Flows}

Let $\mani{Y}$ be a supermanifold and $X \in \sht{\mani{Y}}$ an even vector field. Fix another supermanifold $\mani{S}$. Given a morphism $\gamma : \mani{S} \to \mani{Y}$ we define a \defini{$\mani{S}$-flow of $X$ with initial condition $\gamma$} as a morphism $\gamma_{X} : \mani{D} \to \mani{Y}$, where $\mani{D} \subseteq \real \times \mani{S}$ is an open sub-supermanifold containing $\{0\} \times \mani{S}$, satisfying
\begin{align*}
	\del_{t} \gamma_{X}^{\sharp}(f) = \gamma_{X}^{\sharp}(Xf) \quad \text{ and } \quad \gamma_{X} \circ \iota_{0 \times \mani{S}} = \gamma
\end{align*}
for all $f \in \osh{\mani{Y}}$. Here, $\iota_{0 \times \mani{S}} : \mani{S} \simeq \{0\} \times \mani{S} \mono \mani{D}$ is the inclusion at $0$. In particular, when $\mani{S}=\mani{Y}$ and $\gamma=\id_{\mani{Y}}$, the corresponding flow is simply called the \defini{canonical flow of $X$}.

Given an initial condition $\gamma : \mani{S} \to \mani{Y}$, two $\mani{S}$-flows $\gamma_{1} : \mani{D}_{1} \to \mani{Y}$ and $\gamma_{2} : \mani{D}_{2} \to \mani{Y}$ of $X$ with the initial condition $\gamma$ must agree on $\mani{D}_{1} \cap \mani{D}_{2}$. This intersection makes sense since open sub-supermanifolds are simply restrictions on open sets $\mani{D}_{i} = \mani{Y}|_{|\mani{D}_{i}|}$. We define an order on $\mani{S}$-flows with the same initial condition by ordering the domains, $\gamma_{1} \prec \gamma_{2}$ iff $\mani{D}_{1} \subseteq \mani{D}_{2}$, in such way that $\gamma_{1} = \gamma_{2}|_{\mani{D}_{1}}$. An $\mani{S}$-flow for $X$ is \defini{maximal} if it is maximal in this order among flows with the same initial condition.

\begin{prop}
Let $\mani{Y}$ and $\mani{S}$ be smooth supermanifolds. Given a morphism $\gamma : \mani{S} \to \mani{Y}$ and an even vector field $X \in \sht{\mani{Y}}$ there is a unique $\mani{S}$-flow of $X$ with maximal domain and initial condition $\gamma$.
\end{prop}

\begin{proof}
Lemma 2.1 in \cite{garnierIntegrationVectorFields2013} is a generalization of the above result for non-homogeneous vector fields, which relates to our statement by Example 4.1 in \cite{garnierIntegrationVectorFields2013}.
\end{proof}

We will denote the unique maximal $\mani{S}$-flow of $X \in (\sht{\mani{Y}})_{\bar{0}}$ with initial condition $\gamma : \mani{S} \to \mani{Y}$ by $\gamma_{X} : \mani{D}_{X,\gamma} \to \mani{Y}$. Just as in usual smooth geometry, for every $t \in \real$ there is an open sub-supermanifold $\mani{S}_{t} \subseteq \mani{S}$ such that $\{t\} \times \mani{S}_{t} \subseteq \mani{D}_{X,\gamma}$. We denote $\gamma_{X}|_{t} = \gamma_{X} \circ \iota_{t \times \mani{S}}$ where $\iota_{t \times \mani{S}} : \mani{S}_{t} \simeq \{t\} \times \mani{S}_{t} \mono \mani{D}_{X,\gamma}$. For the canonical flow of $X$, we simply write $\mani{D}_{X}:=\mani{D}_{X,\id_{\mani{Y}}}$ and denote the flow by $\Phi_{X} : \mani{D}_{X} \to \mani{Y}$.

The canonical flow of $X$ is special because every $\mani{S}$-flow factor through it.

\begin{prop}
Let $\mani{Y}$ be a supermanifold and $X \in (\sht{\mani{Y}})_{\bar{0}}$. Given any initial condition $\gamma : \mani{S} \to \mani{Y}$, the maximal $\mani{S}$-flow $\gamma_{X} : \mani{D}_{X,\gamma} \to \mani{Y}$ is given by
\begin{align*}
	|\mani{D}_{X,\gamma}| = (\id_{\real} \times |\gamma|)^{-1}(|\mani{D}_{X}|) \quad \text{ and } \quad  \gamma_{X} = \Phi_{X} \circ (\id_{\real} \times \gamma) \circ \inclu_{\mani{D}_{X,\gamma}}
\end{align*}
where $\inclu_{\mani{D}_{X,\gamma}} : \mani{D}_{X,\gamma} \mono \real \times \mani{S}$ is the inclusion and $\id_{\real} \times \gamma : \real \times \mani{S} \to \real \times \mani{Y}$ is the product morphism.
\end{prop}

\begin{proof}
This comes from the simple observation that the right hand side is an $\mani{S}$-flow of $X$ with initial condition $\gamma$ defined on the maximal domain.
\end{proof}

Another special property of the canonical flow is being a diffeomorphism wherever it may be defined. Explicitly, let $X$ an even vector field on a supermanifold $\mani{Y}$ and $\Phi_{X} : \mani{D}_{X} \to \mani{Y}$ its canonical flow. For each $t \in \real$ there is a maximal open $\mani{D}_{X}(t) \subseteq \mani{Y}$ such that $\{t\} \times \mani{D}_{X}(t) \subseteq \mani{D}_{X}$. We define $\Phi_{X}^{t} : \mani{D}_{X}(t) \to \mani{Y}$ by $\Phi_{X}^{t} = \Phi_{X} \circ \iota_{t \times \mani{D}_{X}(t)}$ where $\iota_{t \times \mani{D}_{X}(t)} : \mani{D}_{X}(t) \simeq \{t\} \times \mani{D}_{X}(t) \mono \mani{D}_{X}$ is the inclusion. As in usual smooth geometry, we have the following properties
\begin{itemize}
	\item $\Phi_{X}^{t}$ sends $\mani{D}_{X}(t)$ diffeomorphically to $\mani{D}_{X}(-t)$, so $\Phi_{X}^{-t}=(\Phi_{X}^{t})^{-1}$;
	\item for all $t_{1},t_{2} \in \real$, if $|t_{1}| \leq |t_{2}|$ then $\mani{D}_{X}(t_{2}) \subseteq \mani{D}_{X}(t_{1})$;
	\item $\Phi_{X}^{t+s} = \Phi_{X}^{t} \circ \Phi_{X}^{s}|_{\mani{D}_{X}(t+s)} = \Phi_{X}^{s} \circ \Phi_{X}^{t}|_{\mani{D}_{X}(t+s)}$ for all $t,s \in \real$.
\end{itemize}

\begin{prop} \label{prop-ODE-up-to-1}
Let $\mani{Y}$ be a supermanifold, $X \in \sht{\mani{Y}}$ an even vector field and $\mani{Z} \subseteq \mani{Y}$ a sub-supermanifold. If $X|_{\mani{Z}} = 0$, then there is an open $\mani{U} \subseteq \mani{Y}$ such that $\mani{Z} \subseteq \mani{U}$ and $[0,1] \times \mani{U} \subseteq \mani{D}_{X}$. Also, if an initial condition $\gamma : \mani{S} \to \mani{Y}$ factors as $\gamma = \inclu_{\mani{U}} \circ \gamma'$, where $\inclu_{\mani{U}} : \mani{U} \mono \mani{Y}$ is the inclusion and $\gamma' : \mani{S} \to \mani{U}$, then $[0,1] \times \mani{S} \subseteq \mani{D}_{X,\gamma}$.
\end{prop}

\begin{proof}
This is true for usual smooth manifolds. If $X|_{\mani{Z}}=0$ then $\red{X}|_{\red{\mani{Z}}}=0$ so we can take $|\mani{U}|$ to be the open that fulfills the statement for $\red{X}$. The last statement comes from the fact that $|\mani{D}_{X,\gamma}| = (\id_{\real} \times |\gamma|)^{-1}(|\mani{D}_{X}|)$.
\end{proof}

\subsubsection{Time-Dependent Vector Fields and Isotopies} \label{subsubsec-td-vec-isoto}

Let $\mani{Y}$ be a supermanifold. A \defini{time-dependent vector field} on $\mani{Y}$ is an even vector field $X \in \sht{I \times \mani{Y}}^{\proj_{2}}$, where $I \subseteq \real$ is some interval and $\proj_{2} : I \times \mani{Y} \to \mani{Y}$ is the projection morphism on the second factor. Since $\sht{I \times \mani{Y}} \simeq \sht{I \times \mani{Y}}^{\proj_{1}} \oplus \sht{I \times \mani{Y}}^{\proj_{2}}$, we can see $X$ as an even vector field on $I \times \mani{Y}$ that is tangent to $\mani{Y}$. For each $s_{0} \in I$, we can define $X|_{s_{0}} \in \sht{\mani{Y}}$ by
\begin{align*}
	X|_{s_{0}}f = \iota_{s_{0} \times \mani{Y}}^{\sharp}(X(f)), \quad \forall f \in \osh{\mani{Y}},
\end{align*}
where we identify $\mani{Y} \simeq \{s_{0}\} \times \mani{Y}$. On the other hand, consider a family of even vector fields $\{X_{s}\}_{s \in I}$ on $\mani{Y}$. We say this family is \defini{smooth} if for any point there are coordinate charts $(x|\theta)$ on $\mani{Y}$ such that the vector fields $X_{s}$ have the form
\begin{align*}
	X_{s} &= \sum_{i=1}^{m} a^{i}_{s} \frac{\del}{\del x^{i}} + \sum_{j=1}^{n} b^{j}_{s} \frac{\del}{\del \theta^{j}}\\
	&= \sum_{i=1}^{m} \sum_{I} \theta^{I} a^{i}_{I}(s,x) \frac{\del}{\del x^{i}} + \sum_{j=1}^{n} \sum_{J} \theta^{J} b^{j}_{J}(s,x) \frac{\del}{\del \theta^{j}}
\end{align*}
where $a^{i}_{I}$ and $b^{j}_{J}$ are smooth functions $\cinf(I \times \real^{m})$. From this local formulas, it follows that a smooth family of vector fields $\{X_{s}\}_{s \in I}$ induces a unique time-dependent vector field $X$ such that $X|_{s}=X_{s}$ for all $s \in I$. This shows that we have two ways of seeing a time-dependent vector field.

Now, using $(t,s)$ as coordinates on $\real \times I$, define the time-independent vector field $X' = \del_{s} \oplus X \in \sht{I \times \mani{Y}}$ and consider its canonical flow $\Phi_{X'} : \mani{D}_{X'} \to I \times \mani{Y}$. It's easy to see that the flow acts on $I$ as sum by the flow time, i.e., $\proj_{1} \circ \Phi_{X'} : \mani{D}_{X'} \to I$ acts on the body as $(t,s,y) \mapsto t+s$. If we fix $s_{0} \in I$, there is an interval $J_{s_{0}} \subseteq \real$ containing zero and an open $\mani{U}_{s_{0}} \subseteq \mani{Y}$ such that $J_{s_{0}} \times \{s_{0}\} \times \mani{U}_{s_{0}} \subseteq \mani{D}_{X'}$. The interval $J_{s_{0}}$ can be chosen as any subinterval of $\{t \in \real \mid t+s_{0} \in I\}$ containing zero, since the flow acts as sum on the interval $I$.

We define $\Psi_{X,s_{0}} : J_{s_{0}} \times \mani{U}_{s_{0}} \to \mani{Y}$ as the composition $\proj_{2} \circ \Phi_{X'} \circ \iota_{J_{s_{0}} \times s_{0} \times \mani{U}_{s_{0}}}$. The map $\Psi_{X,s_{0}}$ satisfies the differential equation
\begin{align*}
	\del_{t} \Psi_{X,s_{0}}^{\sharp}(f) = \Psi_{X,s_{0}}^{\sharp}(X_{s_{0}}f).
\end{align*}
If $[0,1] \subseteq I$, then we can choose $s_{0}=0$ and $J_{s_{0}}=[0,1]$, so we get a morphism $\Psi_{X,0} : [0,1] \times \mani{U}_{0} \to \mani{Y}$. By the properties of the canonical flow, for each $t \in [0,1]$ the morphism $\Psi_{X,0}^{t} : \mani{U}_{0} \to \mani{Y}$, given by $\Psi_{X,0}^{t} := \Psi_{X,0} \circ \iota_{t \times \mani{U}_{0}}$, sends $\mani{U}_{0}$ diffeomorphically to another open sub-supermanifold of $\mani{Y}$.

A \defini{local isotopy} on $\mani{Y}$ is a morphism $\varphi : [0,1] \times \mani{U} \to \mani{Y}$ such that $\mani{U} \subseteq \mani{Y}$ is open and $\varphi^{t} = \varphi \circ \iota_{t \times \mani{U}} : \mani{U} \to \mani{Y}$ sends $\mani{U}$ diffeomorphically onto another open in $\mani{Y}$, for each $t \in [0,1]$. We say that $\varphi$ is a \defini{global isotopy} if $\mani{U}=\mani{Y}$.

As seen in the discussion above, every time-dependent vector field $X \in \sht{[0,1] \times \mani{Y}}^{\proj_{2}}$ induces a local isotopy $\Psi_{X,0} : [0,1] \times \mani{U}_{0} \to \mani{Y}$. We call the map $\Psi_{X,0}$ the \defini{local isotopy induced by $X$}. We call $\mani{U}_{0}$ the \defini{domain} of the local isotopy. Under certain conditions, we can assure that $\Psi_{X,0}$ is a global isotopy, e.g., compactness of $\mani{Y}$.

\begin{prop} \label{prop-isotopy-up-to-1}
Let $\mani{Y}$ be a supermanifold, $X \in \sht{[0,1] \times \mani{Y}}^{\proj_{2}}$ a time-dependent vector field and $\mani{Z} \subseteq \mani{Y}$ a sub-supermanifold. If $X|_{[0,1] \times \mani{Z}} =0$, then $\mani{Z} \subseteq \mani{U}_{0}$, where $\mani{U}_{0}$ is the domain of the local isotopy $\Psi_{X,0} : [0,1] \times \mani{U}_{0} \to \mani{Y}$ of $X$.
\end{prop}

\begin{proof}
This is a direct consequence of Prop. \ref{prop-ODE-up-to-1} applied to the flow of $X' = \del_{s} \oplus X$.
\end{proof}

\subsubsection{Geodesic Flow}

Let $\mani{M}$ be a supermanifold. Fixing another supermanifold $\mani{S}$, we define a \defini{$\mani{S}$-super-curve in $\mani{M}$} as a morphism of supermanifolds $\gamma : \mani{V} \to \mani{M}$ defined on an open $\mani{V} \subseteq \real \times \mani{S}$ containing $\{0\} \times \mani{S}$. Denoting by $t$ the first coordinate of $\real \times \mani{S}$, we define the vector field $\del_{t} \in \sht{\real \times \mani{S}}$ and by $\del_{t} \gamma \in \sht{\mani{V}}^{\gamma}$ the vector field along $\gamma$ given by $\del_{t} \gamma := \sht{}(\gamma)(\del_{t})$. We also define the morphism $\dot{\gamma} : \mani{V} \to \te{}{\mani{M}}$ given locally by
\begin{align*}
	\dot{\gamma}^{\sharp}(F) = \red{F} \circ \del_{t}\red{\gamma} + \sum_{i=1}^{m+n} \del_{t}\gamma^{\sharp}(q^{i}) \frac{\del F}{\del q^{i}}
\end{align*}
on a tangent chart $(q,\dot{q})$. Suppose we have a connection $\nabla$ on $\mani{M}$. Using the pullback connection along $\gamma$, we can define an operator
\begin{align*}
	\dfrac{\nabla}{\de t} &: \sht{\mani{V}}^{\gamma} \to \sht{\mani{V}}^{\gamma}\\
	&: X \mapsto (\gamma^{*}\nabla)_{\del_{t}} X.
\end{align*}
We say that $\gamma : \mani{V} \to \mani{M}$ is a \defini{$\mani{S}$-geodesic in $(\mani{M},\nabla)$} if
\begin{align} \label{eq-super-geodesic}
	\dfrac{\nabla}{\de{t}}(\del_{t} \gamma) = 0
\end{align}
If we have local coordinates $q=(x|\theta) : \mani{M}|_{U} \simeq \real^{m|n}$, this equation takes the local form
\begin{align} \label{eq-super-geodesic-coord}
	\del_{t}^{2} \gamma^{\#}(q^{k}) + \sum_{i,j=1}^{m+n} \del_{t} \gamma^{\#}(q^{j}) \del_{t} \gamma^{\#}(q^{i}) \gamma^{\#}(\CS{i}{j}{k}) = 0, \quad k=1,\dots,m+n.
\end{align}
If $\mani{S}$ is purely odd, i.e., $\mani{S}=\real^{0|r}$ for some $r \in \nat$, an open $\mani{V} \subseteq \real \times \mani{S}$ is the product $I \times \real^{0|r}$ for some open interval $I \subseteq \real$, and the reduction of the above equation is the usual geodesic equation for $\red{\nabla}$ on $\red{\mani{M}}$. So the reduced curve $\red{\gamma} : I \to \red{\mani{M}}$ is a geodesic in $(\red{\mani{M}},\red{\nabla})$.

The geodesic equation on $(\mani{M},\nabla)$ is a second order ODE, so it should be given by a vector field on $\te{}{\mani{M}}$. The \defini{geodesic super-spray} of $\nabla$ is the even horizontal vector field $E^{\nabla} \in \sht{\te{}{\mani{M}}}$ given, on local tangent coordinates $(q,\dot{q})$, by
\begin{align*}
	E^{\nabla} = \sum_{i=1}^{m+n} \dot{q}^{i} \frac{\del}{\del q^{i}} - \sum_{i,j,k=1}^{m+n} \dot{q}^{j} \dot{q}^{i} \CS{i}{j}{k}(q) \frac{\del}{\del \dot{q}^{k}}.
\end{align*}
Using the flow of the geodesic super-spray we can solve the geodesic equations.

\begin{prop} \label{prop-connection-morph}
Let $\mani{M}$ be a supermanifold with a connection $\nabla$. For each supermanifold $\mani{S}$ and each $\gamma : \mani{S} \to \te{}{\mani{M}}$ there is a unique $\mani{S}$-geodesic $\gamma_{\nabla} : \mani{D}_{\nabla,\gamma} \to \mani{M}$ with maximal domain, such that $\dot{\gamma}_{\nabla} \circ \iota_{0} = \gamma$. Explicitly, $\mani{D}_{\nabla,\gamma}=\mani{D}_{E^{\nabla},\gamma}$, $\gamma_{\nabla} = \pi \circ \gamma_{E^{\nabla}}$ and $\dot{\gamma}_{\nabla} = \gamma_{E^{\nabla}} : \mani{D}_{E^{\nabla},\gamma} \to \te{}{\mani{M}}$ is the $\mani{S}$-flow of $E^{\nabla}$ with initial condition $\gamma$.
\end{prop}

\begin{proof}
This is the non-metric version of Theorem 3.13 in \cite{garnierGeodesicFlowRiemannian2012}. The proof comes from noticing that $\varphi : \mani{D} \subseteq \real \times \mani{S} \to \mani{M}$ satisfies the $\mani{S}$-geodesic equation if and only if $\dot{\varphi} : \mani{D} \to \te{}{\mani{M}}$ satisfies the $\mani{S}$-flow equation for $E^{\nabla}$.
\end{proof}

A natural thing to be noticed, is that the reduced vector field $\red{E^{\nabla}}$ is the classical geodesic spray of the reduced connection $\red{\nabla}$. The integral curves of $\red{E^{\nabla}}$ correspond to the velocities of the usual geodesic curves in $(\red{\mani{M}},\red{\nabla})$.

\begin{nb}
Let $\pi : \mani{Y} \to \mani{M}$ be a super fiber bundle. The kernel of $\te{}{\pi} : \te{}{\mani{Y}} \to \pi^{*}\te{}{\mani{M}}$ is a sub super vector bundle $V(\mani{Y}) := \ker \te{}{\pi}$ know as the \defini{vertical bundle} of $\mani{Y}$. We then have a natural exact sequence
\[ \begin{tikzcd}[ampersand replacement = \&]
	0 \arrow{rr}{} \& \& V(\mani{Y}) \arrow[hook]{rr}{} \& \& \te{}{\mani{Y}} \arrow{rr}{\dst{\te{}{\pi}}} \& \& \pi^{*}\te{}{\mani{M}} \arrow{rr}{} \& \& 0
\end{tikzcd} \]
This sequence is split because smooth supermanifolds admit partitions of unity. A \defini{nonlinear} or \defini{Ehresmann connection} on $\mani{Y}$ is simply a choice of splitting of this sequence. This can be realized as choice of sub super vector bundle $H(\mani{Y}) \subseteq \te{}{\mani{Y}}$ such that $\te{}{\mani{Y}} = V(\mani{Y}) \oplus H(\mani{Y})$.

Now given a connection $\nabla$ on $\mani{M}$, as we defined before, one can define an Ehresmann connection $H^{\nabla}(\te{}{\mani{M}})$ on the tangent bundle as the sub super vector bundle associated to the sub-$\osh{\te{}{\mani{M}}}$-module $\mdl{H}^{\nabla}(\te{}{\mani{M}}) \subseteq \sht{\te{}{\mani{M}}}$ locally generated by fields of the form
\begin{align*}
	\sum_{i=1}^{m+n} f^{i} \frac{\del}{\del q^{i}} - \sum_{i,j,k=1}^{m+n} \dot{q}^{j} \dot{q}^{i} \CS{i}{j}{k}(q) \frac{\del}{\del \dot{q}^{k}}
\end{align*}
on a tangent chart $(q,\dot{q})$, where $f^{i} \in \osh{\te{}{\mani{M}}}$ is arbitrary. The geodesic super-spray of $\nabla$ is the unique horizontal vector field such that $\sht{}(\pi) E^{\nabla}=E$ is the Euler vector field of $\te{}{\mani{M}}$. For more details about super-sprays and nonlinear connections we refer to \cite{esrafilianNonlinearConnectionsSupersprays2004}.
\end{nb}

\subsection{The Exponential Morphism} \label{subsec-exp-morphism}

Let $\mani{M}$ be a supermanifold with a connection $\nabla$ and consider its geodesic super-spray $E^{\nabla}$. Let $\mani{U}_{\mani{M}}^{\nabla} := \mani{U}_{0_{\mani{M}}}^{E^{\nabla}}$ be the maximal open sub-supermanifold of $\te{}{\mani{M}}$ such that $0_{\mani{M}} \subseteq \mani{U}_{\mani{M}}^{\nabla}$ and $[0,1] \times \mani{U}_{\mani{M}}^{\nabla} \subseteq \mani{D}_{E^{\nabla}}$. Since $E^{\nabla}|_{0_{\mani{M}}} = 0$, by Prop. \ref{prop-ODE-up-to-1} this open exists. Now, given $\gamma : \mani{S} \to \mani{U}_{\mani{M}}^{\nabla}$ we have $[0,1] \times \mani{S} \subseteq \mani{D}_{\nabla,\gamma}$, so we can restrict the $\mani{S}$-geodesic to time $t=1$. That is, we can define $\gamma_{\nabla}|_{t=1} := \gamma_{\nabla} \circ \iota_{1,\mani{S}} : \mani{S} \to \mani{M}$ where $\iota_{1 \times \mani{S}} : \mani{S} \simeq \{1\} \times \mani{S} \mono \mani{D}_{\nabla,\gamma}$ is the inclusion.

We define a map $e^{\nabla}_{\mani{S}} : \Hom{\catSMan}{\mani{S}}{\mani{U}_{\mani{M}}^{\nabla}} \to \Hom{\catSMan}{\mani{S}}{\mani{M}}$ by
\begin{align*}
	e^{\nabla}_{\mani{S}}(\gamma) := \gamma_{\nabla}|_{t=1}.
\end{align*}
By Prop. \ref{prop-connection-morph}, all parametrized geodesics are obtained by composing the initial condition with the canonical flow of the geodesic super-spray. This guarantees that the family $e^{\nabla}:=(e^{\nabla}_{\mani{S}})_{\mani{S} \in \catSMan}$ is a natural transformation $\Hom{\catSMan}{\entry}{\mani{U}_{\mani{M}}^{\nabla}} \to \Hom{\catSMan}{\entry}{\mani{M}}$. By Yoneda's lemma, there is a unique morphism of supermanifolds $\exp_{\nabla} : \mani{U}_{\mani{M}}^{\nabla} \to \mani{M}$ such that $e^{\nabla} = \exp_{\nabla} \circ (\entry)$, that is,
\begin{align} \label{eq-exponential}
	\exp_{\nabla} \circ \gamma = \gamma_{\nabla}|_{t=1}
\end{align}
for all $\mani{S} \in \catSMan$ and $\gamma \in \Hom{\catSMan}{\mani{S}}{\te{}{\mani{M}}}$. We call $\exp_{\nabla} : \mani{U}_{\mani{M}}^{\nabla} \to \mani{M}$ the \defini{exponential morphism} of $(\mani{M},\nabla)$.

For a usual manifold with connection, $\exp_{\nabla}$ as defined above coincides with the usual definition. For a supermanifold $(\mani{M},\nabla)$, $\red{\exp_{\nabla}}=\exp_{\red{\nabla}}$ is the exponential map of the reduced connection. For each $p \in |\mani{M}|$, we write $\mani{U}_{p}^{\nabla} := \mani{U}_{\mani{M}}^{\nabla} \cap \te{p}{\mani{M}}$ and $\exp_{\nabla,p} : \mani{U}_{p}^{\nabla} \to \mani{M}$ the exponential map restricted to the fiber of $p$.

\begin{nb}
Most calculations involving the exponential morphism can be done using initial conditions $\real^{0|1} \to \te{}{\mani{M}}$, since we only need a point and one odd direction to ``reach'' all the real points and tangent vectors of the supermanifold. Since $\Hom{\catSMan}{\real^{0|1}}{\mani{M}} \simeq \mani{E} = (\te{}{\mani{M}}|_{\red{\mani{M}}})_{\bar{1}}$, this will be a manifestation of Batchelor's theorem (see Theorem \ref{theo-batchelor-connec}).
\end{nb}

\begin{nb}
Our definition of the exponential morphism is closely related to the definition found in \cite{garnierGeodesicFlowRiemannian2012}. There, they define, for each $p \in |\mani{M}|$, an exponential morphism $\exp_{p} : \mani{U}_{p} \to \mani{M}$ on an open $\mani{U}_{p} \subseteq \te{p}{\mani{M}}$. The metric is seen as a superfunction $H$ on $\cote{}{\mani{M}}$, using the isomorphism $g^{\flat} : \te{}{\mani{M}} \to \cote{}{\mani{M}}$, then the geodesic super-spray is given by bringing the Hamiltonian vector field $X_{H}$, relative to the natural symplectic structure of $\cote{}{\mani{M}}$, back to $\te{}{\mani{M}}$. They then show that integral super-curves of this flow on $\te{}{\mani{M}}$ are in bijection with geodesics of the Levi-Civita connection on $\mani{M}$, by bundle projection. When using the Levi-Civita connection of an even metric, our fiber exponential $\exp_{\nabla,p}$ is the same as theirs.
\end{nb}

\begin{prop}[Prop. 4.4 in \cite{garnierGeodesicFlowRiemannian2012}] \label{prop-exp-local-diffeo}
Let $\mani{M}$ be a supermanifold with connection $\nabla$. For each $p \in |\mani{M}|$, the fiber exponential map $\exp_{\nabla,p} : \mani{U}_{p}^{\nabla} \to \mani{M}$ is a local diffeomorphism around zero, more specifically, $\te{0_{p}}{\exp_{\nabla,p}} : \te{0_{p}}{\mani{U}_{p}^{\nabla}} = \te{0_{p}}{\te{p}{\mani{M}}} = \te{p}{\mani{M}} \to \te{p}{\mani{M}}$ is the identity.
\end{prop}

\begin{proof}
Given homogeneous tangent vectors $v \in \te{p}{\mani{M}}_{\bar{0}}$ and $\xi \in \te{p}{\mani{M}}_{\bar{1}}$ tangent vectors we define the super-curves $\gamma_{v} : \real^{0|0} \to \te{}{\mani{M}}$, the constant map $\gamma_{v}=v$, and $\mu_{\xi} : \real^{0|1} \to \te{}{\mani{M}}$ given by $\mu_{\xi}^{\sharp}(F)=\red{F}(0_{p}) + \tau \xi(F)$ for all $F \in \osh{\te{}{\mani{M}}}$ where $\xi$ acts on $F$ as an element of $\te{0_{p}}{\te{p}{\mani{M}}}$. For all $f \in \osh{\mani{M}}$ we have
\begin{align*}
	\te{0_{p}}{\exp_{\nabla,p}}(v)(f) &= \gamma_{v}^{\sharp} \exp_{\nabla,p}^{\sharp}(f)\\
	&= (\exp_{\nabla,p} \circ \gamma_{v})^{\sharp}(f)\\
	&= (\gamma_{v})_{\nabla}^{\sharp}(f)|_{t=1}\\
	&= v(f)
\end{align*}
since $(\gamma_{v})_{\nabla} : \real^{1|0} \to \mani{M}$ is the even super-curve corresponding to the unique geodesic on $(\red{\mani{M}},\red{\nabla})$ starting on $v$. On the LHS $v$ is considered an element of $\te{0_{p}}{\te{p}{\mani{M}}}_{\bar{0}}$, while on the RHS is an element of $\te{p}{\mani{M}}_{\bar{0}}=\te{p}{\red{\mani{M}}}$. Now for $\xi$ odd, we have
\begin{align*}
	\te{0_{p}}{\exp_{\nabla,p}}(\xi)(f) &= \del_{\tau} \mu_{\xi}^{\sharp} \exp_{\nabla,p}^{\sharp} (f)\\
	&= \del_{\tau} (\exp_{\nabla,p} \circ \mu_{\xi})^{\sharp} (f)\\
	&= \del_{\tau} (\mu_{\xi})_{\nabla}^{\sharp}(f) |_{t=1}\\
	&= \xi(f)
\end{align*}
where $(\mu_{\xi})_{\nabla} : \real^{1|1} \to \mani{M}$, given by $(\mu_{\xi})_{\nabla}^{\sharp}(f) = \red{f}(p) + \tau t \xi(f)$, is the unique super-geodesic starting at $\xi$.
\end{proof}

\begin{prop}
Let $\mani{M}$ be a supermanifold with connection $\nabla$. For each $p \in |\mani{M}|$, the derivative $\te{0_{p}}{\exp_{\nabla}} : \te{0_{p}}{\te{}{\mani{M}}} \to \te{p}{\mani{M}} $ can be identified with the sum map $\te{p}{\mani{M}} \oplus \te{p}{\mani{M}} \to \te{p}{\mani{M}} : v \oplus u \mapsto v+u$.
\end{prop}

\begin{proof} \label{prop-texp-sum}
Since $\exp_{\nabla}|_{0_{\mani{M}}} : 0_{\mani{M}} \to \mani{M}$ is the inverse isomorphism of the zero section map $\mani{M} \to 0_{\mani{M}} \mono \te{}{\mani{M}}$, the derivative $\te{0_{p}}{\exp_{\nabla}|_{0_{\mani{M}}}} : \te{0_{p}}{0_{\mani{M}}} \to \te{p}{\mani{M}}$ is also an isomorphism, that is identity if we identify the zero section with $\mani{M}$. By decomposing
\begin{align*}
	\te{0_{p}}{\mani{U}_{\mani{M}}^{\nabla}}=\te{0_{p}}{\te{}{\mani{M}}} = \te{0_{p}}{0_{\mani{M}}} \oplus \te{0_{p}}{\te{p}{\mani{M}}} \simeq \te{p}{\mani{M}} \oplus \te{p}{\mani{M}},
\end{align*}
the full derivative $\te{0_{p}}{\exp_{\nabla}} : \te{0_{p}}{\mani{U}_{\mani{M}}^{\nabla}} \to \te{p}{\mani{M}}$ can be written as the sum map $\te{p}{\mani{M}} \oplus \te{p}{\mani{M}} \to \te{p}{\mani{M}}: v \oplus u \mapsto v+u$.
\end{proof}

\subsection{Tubular Neighborhoods} \label{subsec-tubular-neigh}

Let $\mani{M}$ be a supermanifold and $\mani{X} \subseteq \mani{M}$ a sub-supermanifold. A \defini{tubular neighborhood} of $\mani{X}$ is the choice of a super vector bundle $\pi: \mani{N} \to \mani{X}$ and a morphism $\varphi : \mani{N}_{0} \to \mani{M}$ such that
\begin{itemize}
	\item $\mani{N}_{0}$ is an open sub-supermanifold of $\mani{N}$ containing the zero section $0_{\mani{X}}$;
	\item $\varphi$ is an open embedding, i.e., sends $\mani{N}_{0}$ isomorphically onto an open sub-supermanifold $\mani{M}_{0} \subseteq \mani{M}$, containing $\mani{X}$, such that the diagram
	\[ \begin{tikzcd}
		\mani{N}_{0} \arrow{rr}{\dst{\varphi}} && \mani{M}\\
		&&\\
		& \mani{X} \arrow[hook]{uul}{\dst{\zero_{\mani{X}}}} \arrow[swap, hook]{uur}{\dst{\inclu_{\mani{X}}}} &
	\end{tikzcd} \]
	is commutative.
\end{itemize}
The morphism $\varphi$ is called the \defini{tubular map} while its image $\mani{M}_{0}$ is the \defini{tube} around $\mani{X}$. We say that the tubular neighborhood is \defini{total} if $\mani{N}_{0}=\mani{N}$. If $\mani{M}_{0}=\mani{M}$ then we say that the tube is \defini{global}.

\begin{nb} \label{nb-total-tub}
We note that any tubular neighborhood can be made total, i.e., given any open $\mani{N}_{0} \subseteq \mani{N}$ that contains the zero section, we can choose an embedding $\sigma : \mani{N} \mono \mani{N}_{0}$ that preserves the zero section and sends $\mani{N}$ diffeomorphically onto a smaller open inside $\mani{N}_{0}$. So a tubular neighborhood $\varphi : \mani{N}_{0} \to \mani{M}$ gives rise to a total tubular neighborhood $\varphi \circ \sigma : \mani{N} \to \mani{M}$. An embedding $\sigma : \mani{N} \mono \mani{N}_{0}$ preserving the zero section can be constructed using partitions of unity and linear rescalings, just as for ordinary smooth manifolds.
\end{nb}

\begin{nb}
By different methods, the authors in \cite{cuecaDeformationsLagrangianNQsubmanifolds2024} (Section 3.1) define tubular neighborhoods and prove the existence theorem in the context of $\nat$-graded manifolds.
\end{nb}

\begin{prop} \label{prop-lemma-tubular}
Let $\mani{Y}$ and $\mani{Z}$ be supermanifolds. Suppose we are given another supermanifold $\mani{X}$ with embeddings $\iota_{0} : \mani{X} \mono \mani{Y}$ and $\iota_{1} : \mani{X} \mono \mani{Z}$ and a morphism $\varphi : \mani{Y} \to \mani{Z}$ commuting the diagram
\[ \begin{tikzcd}
	\mani{Y} \arrow{rr}{\dst{\varphi}} && \mani{Z}\\
	&&\\
	& \mani{X} \arrow[hook]{uul}{\dst{\iota_{0}}} \arrow[swap, hook]{uur}{\dst{\iota_{1}}} &
\end{tikzcd} \]
If $\te{\red{\iota_{0}}(x)}{\varphi} : \te{\red{\iota_{0}}(x)}{\mani{Y}} \to \te{\red{\iota_{1}}(x)}{\mani{Z}}$ is an isomorphism for all $x \in |\mani{X}|$, then there are open subsets $F \subseteq |\mani{Y}|$ and $G \subseteq |\mani{Z}|$ such that $\red{\iota_{0}}(|\mani{X}|) \subseteq F$, $\red{\iota_{1}}(|\mani{X}|) \subseteq G$ and the restriction $\varphi|_{F}^{G} : \mani{Y}|_{F} \to \mani{Z}|_{G}$ is an isomorphism.
\end{prop}

\begin{proof}
We adapt part of the proof of the existence of usual tubular neighborhoods in smooth manifolds, found in \cite{langDifferentialManifolds1985}, Chapter IV, Theorem 9.

For each $x \in |\mani{X}|$ there are open neighborhoods $U_{x} \subseteq |\mani{Y}|$, of $\red{\iota_{0}}(x)$, and $V_{x} \subseteq |\mani{Z}|$, of $\red{\iota_{1}}(x)$, such that $\varphi_{x} := \varphi|_{U_{x}}^{V_{x}} : \mani{Y}|_{U_{x}} \to \mani{Z}|_{V_{x}}$ is an isomorphism. This follows directly from Theorem 4.4.1 in \cite{varadarajanSupersymmetryMathematiciansIntroduction2004}. Let $\{W_{i}\}_{i \in I}$ be a locally finite open cover of $\iota_{1}(|\mani{X}|)$ such that $\conj{W_{i}} \subseteq V_{x_{i}}$ for all $i \in I$. Now, for each $x \in |\mani{X}|$ there is some open neighborhood $G_{x}$ of $\red{\iota_{1}}(x)$ that intercepts only a finite number of $\conj{W}_{i_{1}},\dots,\conj{W}_{i_{r}}$. Shrinking $G_{x}$ enough, we can assume that $\red{\iota_{1}}(x) \in G_{x} \subseteq W_{i_{j}}$, $j=1,\dots,r$. Let $\psi_{x} := \varphi_{x}^{-1}$. The morphisms $\psi_{x_{1}},\dots,\psi_{x_{i_{r}}}$ are equal when restricted to $G_{x}$, since they are inverses of $\varphi_{x_{i_{1}}},\dots,\varphi_{x_{i_{r}}}$, which are restrictions of $\varphi$. In other words, the open sets $\red{\varphi_{x_{i_{1}}}}^{-1}(G_{x}) = \cdots = \red{\varphi_{x_{i_{r}}}}^{-1}(G_{x})$ are all equal, so denoting $F_{x} = \red{\varphi_{x_{i_{1}}}}^{-1}(G_{x})$, we have $\psi_{x_{i_{1}}}|_{G_{x}}^{F_{x}} = \cdots = \psi_{x_{i_{r}}}|_{G_{x}}^{F_{x}}$.

Let $F = \bigcup_{x \in |\mani{X}|} F_{x}$ and $G = \bigcup_{x \in |\mani{X}|} G_{x}$. On the open $G$, the morphisms $\psi_{x}$ glue to a morphism $\psi : \mani{Z}|_{G} \to \mani{Y}|_{F}$ that is inverse to $\varphi|_{F}^{G} : \mani{Y}|_{F} \to \mani{Z}|_{G}$.
\end{proof}

Let $\mani{M}$ be a smooth supermanifold and $\mani{X} \subseteq \mani{M}$ a sub-supermanifold. The \defini{normal bundle} of $\mani{X}$ is the super vector bundle $\nbun{}{\mani{X}} := (\te{}{\mani{M}}|_{\mani{X}})/\te{}{\mani{X}} \to \mani{X}$. There is a natural exact sequence
\[ \begin{tikzcd}
	0 \arrow{rr}{} && \te{}{\mani{X}} \arrow[hook]{rr}{} && \te{}{\mani{M}}|_{\mani{X}} \arrow{rr}{} && \nbun{}{\mani{X}} \arrow{rr}{} \arrow[hook, dashed, bend left=20]{ll}{\dst{\sigma}} && 0
\end{tikzcd} \]
which is split because smooth supermanifolds admit partitions of unity. Fix a splitting $\sigma$ of the sequence and denote by $\nbun{}{\mani{X}}^{\sigma}$ the subbundle of $\te{}{\mani{M}}|_{\mani{X}}$ corresponding to $\sigma$. Then $\te{}{\mani{M}}|_{\mani{X}} = \te{}{\mani{X}} \oplus \nbun{}{\mani{X}}^{\sigma}$.

Now, fix a connection $\nabla$ on $\mani{M}$ and consider the exponential morphism $\exp_{\nabla} : \mani{U}_{\mani{M}}^{\nabla} \to \mani{M}$. Since $0_{\mani{X}} \subseteq 0_{\mani{M}} \subseteq \mani{U}_{\mani{M}}^{\nabla}$, the intersection $\mani{N}_{1} := \mani{U}_{\mani{M}}^{\nabla} \cap \nbun{}{\mani{X}}^{\sigma}$ is an open sub-supermanifold of $\nbun{}{\mani{X}}^{\sigma}$ that contains the zero section $0_{\mani{X}}$. Let $\varphi := \exp_{\nabla}|_{\mani{N}_{1}} : \mani{N}_{1} \to \mani{M}$ be the restriction of the exponential morphism.

\begin{prop} \label{prop-tubular-neib-theo}
The morphism $\varphi : \mani{N}_{1} \to \mani{M}$ defined above is a local diffeomorphism around the zero section $0_{\mani{X}}$. Further, there is an open sub-supermanifold $\mani{N}_{0} \subseteq \mani{N}_{1}$ containing the zero section $0_{\mani{X}}$ such that $\nbun{}{\mani{X}}^{\sigma} \to \mani{X}$ is a tubular neighborhood of $\mani{X}$ with tubular map $\varphi|_{\mani{N}_{0}}$.
\end{prop}

\begin{proof}
Fixing $x \in |\mani{X}|$, we further decompose $\te{0_{x}}{\te{}{\mani{M}}}$ using the normal bundle splitting and Prop. \ref{prop-texp-sum}, to get that $\te{0_{x}}{\varphi} : \te{0_{x}}{\mani{N}_{1}} \to \te{x}{\mani{M}}$ is an isomorphism. Explicitly,
\begin{align*}
	\te{0_{x}}{\te{}{\mani{M}}} & \simeq \te{x}{\mani{M}} \oplus \te{0_{x}}{\te{x}{\mani{M}}}\\
	& \simeq \te{x}{\mani{X}} \oplus \nbun{x}{\mani{X}} \oplus \te{x}{\mani{M}}\\
	& \simeq \underbrace{\te{x}{\mani{X}}}_{\vesp{V}_{1}} \oplus \underbrace{\nbun{x}{\mani{X}}}_{\vesp{V}_{2}} \oplus \underbrace{\te{x}{\mani{X}}}_{\vesp{V}_{3}} \oplus \underbrace{\nbun{x}{\mani{X}}}_{\vesp{V}_{4}}
\end{align*}
in which the derivative $\te{0_{x}}{\exp_{\nabla}}$ sends vectors in this decomposition to their sum in $\te{x}{\mani{M}}$. So the restriction $\te{0_{x}}{\varphi} = \te{0_{x}}{\exp_{\nabla}}|_{\te{0_{x}}{\mani{N}_{1}}}$ sends vectors in $\te{0_{x}}{\mani{N}_{1}} \simeq \vesp{V}_{1} \oplus \vesp{V}_{4}$ to their sum in $\te{x}{\mani{M}}$, which is an isomorphism since the sum is also direct in the codomain.

By Prop. \ref{prop-lemma-tubular}, there is some open sub-supermanifold $\mani{N}_{0} \subseteq \mani{N}_{1} \subseteq \nbun{}{\mani{X}}^{\sigma}$, containing the zero section $0_{\mani{X}}$, and some open $\mani{G} \subseteq \mani{M}$, containing $\mani{X}$, such that $\varphi$ restricts to an isomorphism between $\mani{N}_{0}$ and $\mani{G}$ and sending $0_{\mani{X}}$ to $\mani{X}$.
\end{proof}

\begin{prop}[Corollary]
Let $\mani{M}$ be a smooth supermanifold. Any sub-supermanifold $\mani{X} \subseteq \mani{M}$ admits a tubular neighborhood around it.
\end{prop}

\begin{proof}
Simply choose a connection on $\mani{M}$ and use Prop. \ref{prop-tubular-neib-theo}.
\end{proof}

\subsection{Equivariant Theory} \label{subsec-equivariant}

\subsubsection{$\mani{G}$-Supermanifolds}

Let $\mani{G}$ be a Lie group. A \defini{$\mani{G}$-supermanifold} is a pair $(\mani{M},\alpha)$ where $\mani{M}$ is a supermanifold and $\alpha : \mani{G} \times \mani{M} \to \mani{M}$ is a morphism of supermanifolds commuting the diagrams
\[ \begin{tikzcd}
	\mani{G} \times \mani{G} \times \mani{M} \arrow[swap]{dd}{\dst{\id_{\mani{G}} \times \alpha}} \arrow{rr}{\dst{\mu \times \id_{\mani{M}}}} && \mani{G} \times \mani{M} \arrow{dd}{\dst{\alpha}} \\
	&& \\
	\mani{G} \times \mani{M} \arrow{rr}{\dst{\alpha}} && \mani{M}
\end{tikzcd} \]
and
\[ \begin{tikzcd}
	 \mani{M}= \real^{0|0} \times \mani{M} \arrow[swap]{ddrr}{\dst{\id_{\mani{M}}}} \arrow{rr}{\dst{e_{\mani{G}}}} && \mani{G} \times \mani{M} \arrow{dd}{\dst{\alpha}}\\
	 && \\
	 && \mani{M}
\end{tikzcd} \]
where $\mu : \mani{G} \times \mani{G} \to \mani{G}$ is the multiplication map and $e_{\mani{G}} : \real^{0|0} \to \mani{G}$ is the map choosing the identity element. For each $g \in \mani{G}$, the composition
\begin{align*}
	\alpha_{g} = \alpha \circ \iota_{g} : \mani{M} \simeq \{g\} \times \mani{M} \mono \mani{G} \times \mani{M} \xrightarrow{\alpha} \mani{M}
\end{align*}
is a diffeomorphism, compatible with multiplication by $\mani{G}$, so the map
\begin{align*}
	\wdh{\alpha} &: \mani{G} \to \Aut{\catSMan}{\mani{M}}\\
	& : g \mapsto \alpha_{g}
\end{align*}
is an homomorphism. For each $g \in \mani{G}$, the automorphism $\alpha_{g} : \mani{M} \to \mani{M}$ is given by a pair $(|\alpha_{g}|,\alpha_{g}^{\sharp})$ where $|\alpha_{g}|$ is a diffeomorphism of $\red{\mani{M}}$ and $\alpha_{g}^{\sharp} : \osh{\mani{M}} \to \osh{\mani{M}}$ is an isomorphism of sheaves covering $|\alpha_{g}|$. On an open $U \subseteq |\mani{M}|$, $\alpha_{g}^{\sharp}$ is an isomorphism of super algebras $\osh{\mani{M}}(|\alpha_{g}|(U)) \to \osh{\mani{M}}(U)$. Notice that, for all $g,h \in \mani{G}$, we have $\alpha_{gh}^{\sharp} = \alpha_{h}^{\sharp} \circ \alpha_{g}^{\sharp}$ which covers $|\alpha_{gh}| = |\alpha_{g}| \circ |\alpha_{h}|$.

A \defini{$\mani{G}$-equivariant super-$\osh{\mani{M}}$-module} on $(\mani{M},\alpha)$ is a pair $(\mdl{V},\phi)$ where $\mdl{V}$ is a super-$\osh{\mani{M}}$-module and $\phi = (\phi_{g})_{g \in \mani{G}}$ is a family of isomorphisms $\phi_{g} : \mdl{V} \to \alpha_{g}^{*}\mdl{V}$ satisfying $\phi_{gh} = \alpha_{h}^{*}(\phi_{g}) \circ \phi_{h}$ for all $g,h \in \mani{G}$ and $\phi_{e}=\id_{\mdl{V}}$.

We have two natural $\mani{G}$-equivariant super-$\osh{\mani{M}}$-modules on $(\mani{M},\alpha)$:
\begin{itemize}
	\item the tangent sheaf $\sht{\mani{M}}$ has the action $\sht{}(\alpha) = (\sht{}(\alpha_{g}))_{g \in \mani{G}}$ given by the derivative
	\begin{align*}
		\sht{}(\alpha_{g}) &: \sht{\mani{M}}(U) \to (\alpha_{g}^{*}\sht{\mani{M}})(U) \simeq \sht{\mani{M}}^{\alpha_{g}}(U) \\
		&: X \mapsto \sht{}(\alpha_{g})X=X \circ \alpha_{g}^{\sharp}
	\end{align*}
	on each open $U \subseteq |\mani{M}|$.
	\item the cotangent sheaf $\sht{\mani{M}}^{\vee}$ has the action $\sht{}^{\vee}(\alpha)=(\sht{}^{\vee}(\alpha_{g}))_{g \in \mani{G}}$ where
	\begin{align*}
		\sht{}^{\vee}(\alpha_{g}) :  \sht{\mani{M}}^{\vee}(U) \to (\alpha_{g}^{*}\sht{\mani{M}}^{\vee})(U) \simeq \sht{\mani{M}}^{\alpha_{g}}(U)^{\vee}
	\end{align*}
	is given by $\sht{}^{\vee}(\alpha_{g})(\eta)(X)=\eta(\sht{}(\alpha_{g^{-1}})X) \in \osh{\mani{M}}(U)$, for all $X \in \sht{\mani{M}}(U)$.
\end{itemize}

Given another supermanifold $\mani{V}$, the set of morphisms $\Hom{}{\mani{V}}{\mani{M}}$ inherits an action given by $g \varphi := (|\alpha_{g}| \circ |\varphi|,\varphi^{\sharp} \circ \alpha_{g}^{\sharp})$. We have two important particular cases of this action:
\begin{itemize}
	\item if $\mani{V} \subseteq \real \times \mani{S}$ is open, we have an action on the set of $\mani{S}$-super-curves $\Hom{}{\mani{V}}{\mani{M}}$;
	\item if $\mani{V} = \mani{S}$, we have an action on the set of initial conditions $\Hom{}{\mani{S}}{\te{}{\mani{M}}}$ of geodesic equations.
\end{itemize}
If we fix $g \in \mani{G}$ and a morphism $\varphi : \mani{V} \to \mani{M}$, we define a super-$\osh{\mani{V}}$-linear map of sheaves $\sht{\mani{V}}^{\varphi} \to \sht{\mani{V}}^{g\varphi} : X \mapsto gX$ by
\begin{align*}
	(gX)(f) = X(\alpha_{g}^{\sharp}(f))
\end{align*}
for $g \in \mani{G}$, $X \in \sht{\mani{V}}^{\varphi}(V)$, $f \in \osh{\mani{M}}(U)$, $V \subseteq |g\varphi|^{-1}(U)$.

If a $\mani{G}$-equivariant super-$\osh{\mani{M}}$-module $(\mdl{V},\phi)$ is locally free finite dimensional, the corresponding super vector bundle $\pi: \mani{E}(\mdl{V}) \to \mani{M}$ gets an unique action $\mani{G} \times \mani{E}(\mdl{V}) \to \mani{M}$ that makes $\pi$ a $\mani{G}$-equivariant morphism. We only care about the particular case of the tangent bundle. The \defini{tangent action} of $\mani{G}$ on $\te{}{\mani{M}}$ is the morphism
\[ \begin{tikzcd}
	\alpha' : \mani{G} \times \te{}{\mani{M}} \arrow[hook]{rrr}{\dst{\zero_{\mani{G}} \times \id_{\te{}{\mani{M}}}}} &&& \te{}{\mani{G}} \times \te{}{\mani{M}} = \te{}{\mani{G} \times \mani{M}} \arrow{r}{\dst{\te{}{\alpha}}} & \te{}{\mani{M}}
\end{tikzcd} \]
For each $g \in \mani{G}$, the diffeomorphism $\alpha'_{g} = \te{}{\alpha_{g}} : \te{}{\mani{M}} \to \te{}{\mani{M}}$ is an isomorphism of super vector bundles covering $\alpha_{g}$, so we get an homomorphism
\begin{align*}
	\wdh{\alpha'} &: \mani{G} \to \Aut{\catSVB{}}{\te{}{\mani{M}}}\\
	&: g \mapsto \te{}{\alpha_{g}}.
\end{align*}
On charts $(q_{i},\dot{q}_{i}) : \te{}{\mani{M}}|_{\te{}{U_{i}}} \simeq \real^{m|n} \times \real^{m|n}$, $i=1,2$, such that $|\alpha_{g}|(U_{1})=U_{2}$, we have
\begin{align*}
	\alpha_{g}'^{\sharp}(q_{2}^{i}) &= \alpha_{g}^{\sharp}(q_{2}^{i}),\\
	\alpha_{g}'^{\sharp}(\dot{q}_{2}^{i}) &= \sum_{j=1}^{m+n} \dot{q}_{1}^{j} \frac{\del}{\del q_{1}^{j}} \alpha_{g}^{\sharp}(q_{2}^{i}).
\end{align*}

\subsubsection{Invariant Connections}

Let $(\mani{M},\alpha)$ be a $\mani{G}$-supermanifold. A connection $\nabla : \sht{\mani{M}} \to \sht{\mani{M}}^{\vee} \otimes_{\osh{\mani{M}}} \sht{\mani{M}}$ on $\mani{M}$ is called \defini{$\mani{G}$-invariant} if
\begin{align*}
	\nabla_{gX}(gY) = g \nabla_{X} Y
\end{align*}
for all $g \in \mani{G}$ and $X,Y \in \sht{\mani{M}}$.

\begin{prop}
Let $(\mani{M},\alpha)$ be a $\mani{G}$-supermanifold. If $\mani{G}$ is compact, then there is some $\mani{G}$-invariant connection on $(\mani{M},\alpha)$.
\end{prop}

\begin{proof}
Let $\nabla$ be any connection on $\mani{M}$. We define a new connection $\nabla^{\mani{G}}$ on $\mani{M}$ by
\begin{align*}
	\nabla^{\mani{G}}_{X} Y := \frac{1}{\vol_{\mu}(\mani{G})} \int_{\mani{G}} g(\nabla_{g^{-1}X} (g^{-1}Y)) \mu_{g}
\end{align*}
where $\mu \in \forma{}{\mathrm{top}}(\mani{G})$ is an invariant volume form on $\mani{G}$. We readily verify that $\nabla^{\mani{G}}_{X}$ is $\mani{G}$-invariant: using the invariance of $\mu$, we make the change of variables $g=hg'$ and we have
\begin{align*}
	\nabla^{\mani{G}}_{hX}(hY) &= \frac{1}{\vol_{\mu}(\mani{G})} \int_{\mani{G}} g(\nabla_{g^{-1}hX} (g^{-1}hY)) \mu_{g}\\
	&= \frac{1}{\vol_{\mu}(\mani{G})} \int_{\mani{G}} hg'(\nabla_{g'^{-1}X} (g'^{-1}Y)) \mu_{g'}\\
	&= h \left( \frac{1}{\vol_{\mu}(\mani{G})} \int_{\mani{G}} g'(\nabla_{g'^{-1}X} (g'^{-1}Y)) \mu_{g'} \right)\\
	&= h \nabla^{\mani{G}}_{X} Y.
\end{align*}
\end{proof}

\begin{prop} \label{prop-invariant-connec}
Let $(\mani{M},\alpha)$ be a $\mani{G}$-supermanifold for some Lie group $\mani{G}$. If $\nabla$ is a $\mani{G}$-invariant connection on $(\mani{M},\alpha)$, then:
	\begin{itemize}
		\item[(i)] for any supermanifold $\mani{S}$ and any morphism $\gamma : \mani{S} \to \te{}{\mani{M}}$, we have $(g\gamma)_{\nabla} = g\gamma_{\nabla}$;
		\item[(ii)] the domain of the exponential morphism $\mani{U}^{\nabla}_{\mani{M}} \subseteq \te{}{\mani{M}}$ is invariant by the tangent action;
		\item[(iii)] the exponential morphism $\exp_{\nabla} : \mani{U}^{\nabla}_{\mani{M}} \to \mani{M}$ is equivariant.
	\end{itemize}
\end{prop}

\begin{proof}
(i) This comes by straight calculation of the geodesic equation in coordinates and is completely analogous to the case of ordinary (non-super) geometry.

(ii) The statement is true for ordinary (non-super) manifolds (Prop. 1.1 and 1.4 in \cite{koba}, Chapter IV). Since the body of $\mani{U}^{\nabla}_{\mani{M}}$ is the open domain of the reduced connection $\red{\nabla}$ and $\mani{G}$ acts by even transformations, the statement follows.

(iii) In general, given a $\mani{G}$-supermanifold $\mani{N}$, we can see the hom-functor $\mani{S} \mapsto \Hom{\catSMan}{\mani{S}}{\mani{N}}$ as a functor with values in $\mani{G}$-sets $\catSMan^{\op} \to \mani{G}\text{-}\catSet$. A functor $\func{F} \in \catFun{\catSMan^{\op}}{\mani{G}\text{-}\catSet}$ will be called a $\mani{G}$-functor if $\func{F}(\varphi): \func{F}(\mani{S}') \to \func{F}(\mani{S})$ is equivariant for any $\mani{S},\mani{S}' \in \catSMan$ and $\varphi : \mani{S} \to \mani{S}'$. $\mani{G}$-functors have a canonical $\mani{G}$ action and, in particular, $\Hom{\catSMan}{\entry}{\mani{N}}$ is a $\mani{G}$-functor for any $\mani{G}$-supermanifold $\mani{N}$.

Lets return to the case at hand. By (ii), $\mani{U}^{\nabla}_{\mani{M}}$ is a sub-$\mani{G}$-supermanifold of $\te{}{\mani{M}}$. Now, let $e^{\nabla} : \Hom{\catSMan}{\entry}{\mani{U}^{\nabla}_{\mani{M}}} \to \Hom{\catSMan}{\entry}{\mani{M}}$ be the natural transformation that defines the exponential morphism. By (i), this natural transformation is an equivariant morphism of $\mani{G}$-functors so, we conclude that the exponential morphism $\exp_{\nabla} : \mani{U}^{\nabla}_{\mani{M}} \to \mani{M}$ is equivariant.
\end{proof}

\subsubsection{Equivariant Tubular Neighborhoods}

Let $\mani{G}$ be a Lie group and $(\mani{M},\alpha)$ be a $\mani{G}$-supermanifold. Suppose we have an invariant sub-supermanifold $\mani{X} \subseteq \mani{M}$. We define a \defini{$\mani{G}$-tubular neighborhood} of $\mani{X}$ as a $\mani{G}$-equivariant super vector bundle $\pi : (\mani{N},\beta) \to (\mani{M},\alpha)$ with a morphism $\varphi : \mani{N}_{0} \to \mani{M}$ such that
\begin{itemize}
	\item the zero section $0_{\mani{X}}$ is invariant in $(\mani{N},\beta)$;
	\item $\mani{N}_{0}$ is an invariant open sub-supermanifold in $(\mani{N},\beta)$ containing the zero section $0_{\mani{X}}$;
	\item $\varphi$ is an equivariant open embedding, such that the diagram of equivariant morphisms
	\[ \begin{tikzcd}
		\mani{N}_{0} \arrow{rr}{\dst{\varphi}} && \mani{M}\\
		&&\\
		& \mani{X} \arrow[hook]{luu}{\dst{\zero_{\mani{X}}}} \arrow[hook, swap]{ruu}{\dst{\inclu_{\mani{X}}}} &
	\end{tikzcd} \]
	is commutative.
\end{itemize}

If $\mani{X} \subseteq \mani{M}$ is an invariant sub-supermanifold, the normal bundle $\nbun{}{\mani{X}} \to \mani{X}$ is naturally an equivariant vector bundle. To get an equivariant tubular neighborhood using a connection, as before, we need an equivariant splitting of the normal bundle exact sequence.
\[ \begin{tikzcd}
	0 \arrow{rr}{} && \te{}{\mani{X}} \arrow[hook]{rr}{} && \te{}{\mani{M}}|_{\mani{X}} \arrow{rr}{} && \nbun{}{\mani{X}} \arrow{rr}{} \arrow[hook, dashed, bend left=20]{ll}{\dst{\sigma}} && 0
\end{tikzcd} \]
In other words, we need an equivariant sub vector bundle $\nbun{}{\mani{X}}^{\sigma} \subseteq \te{}{\mani{M}}|_{\mani{X}}$ with an equivariant direct sum $\te{}{\mani{M}}|_{\mani{X}} = \te{}{\mani{X}} \oplus \nbun{}{\mani{X}}^{\sigma}$. We'll say that such a bundle $\nbun{}{\mani{X}}^{\sigma}$ is a \defini{$\mani{G}$-equivariant splitting} of the normal bundle sequence.

Another technical detail we will need is that the reduced action $\red{\alpha} : \mani{G} \times \red{\mani{M}} \to \red{\mani{M}}$ is proper. In this case, we'll say that $(\mani{M},\alpha)$ is a \defini{proper $\mani{G}$-supermanifold}.

\begin{prop}[Equivariant Tubular Neighborhood Theo.] \label{prop-equivariant-tub-nei-theo}
Let $\mani{G}$ be a Lie group and $(\mani{M},\alpha)$ be a proper $\mani{G}$-manifold with an invariant connection $\nabla$ and an invariant sub-supermanifold $\mani{X} \subseteq \mani{M}$. If the normal bundle sequence of $\mani{X}$ admits a $\mani{G}$-equivariant splitting $\nbun{}{\mani{X}}^{\sigma}$, then the exponential morphism $\exp_{\nabla}$ can be restricted to an equivariant diffeomorphism $\mani{N}_{0}' \to \mani{M}_{0}'$ for some invariant neighborhoods $\mani{N}_{0}' \subseteq \nbun{}{\mani{X}}^{\sigma}$ and $\mani{M}_{0}' \subseteq \mani{M}$ of $0_{\mani{X}}$ and $\mani{X}$, respectively.
\end{prop}

\begin{proof}
All steps of the proof follow analogously to the case without group actions, except for the existence of the open $\mani{N}_{0} \subseteq \mani{U}^{\nabla}_{\mani{M}} \cap \nbun{}{\mani{X}}^{\sigma}$ that is sent diffeomorphically to an open neighborhood of $\mani{X}$ in $\mani{M}$ by $\exp_{\nabla}$. Of course such an open exists, however we cannot guarantee that it is invariant in general.

Using the properness of the $\mani{G}$ action, we can find a smaller neighborhood $\mani{N}_{0}' \subseteq \mani{N}_{0}$ of $\mani{X}$ that is invariant. First, if the action $\mani{G} \times \red{\mani{M}} \to \red{\mani{M}}$ is proper, then all the induced actions of $\mani{G}$ on $\red{\mani{X}}$, $\te{}{\red{\mani{M}}}$, $\red{\nbun{}{\mani{X}}^{\sigma}}$ are proper. Let $N_{0} = |\mani{N}_{0}|$ and define
\begin{align*}
	N_{0}' := \{ v \in N_{0} \mid \forall g \in \mani{G}, gv \in N_{0} \}
\end{align*}
which is equal to $N_{0}' = N \setminus ( \mani{G}(N \setminus N_{0}))$ where $N=|\nbun{}{\mani{X}}^{\sigma}|$. Since the action is proper, $\mani{G}(N \setminus N_{0})$ is closed, so $N_{0}'$ is open. We conclude the proof taking $\mani{N}_{0}' := \nbun{}{\mani{X}}^{\sigma}|_{N_{0}'}$, so that $\mani{N}_{0}'$ is an invariant open sub-supermanifold of $\nbun{}{\mani{X}}^{\sigma}$ that is sent diffeomorphically to an open neighborhood $\mani{M}_{0}' \subseteq \mani{M}$ of $\mani{X}$ by $\exp_{\nabla}$. Since $\exp_{\nabla}$ is equivariant and $\mani{N}_{0}'$ is invariant, the diffeomorphism $\mani{N}_{0}' \to \mani{M}_{0}'$ is equivariant.
\end{proof}

\section{Applications: Equivariant Batchelor's Theorem and Lagrangian Tubular Neighborhoods} \label{sect-aplications}

In this section we apply the concepts previously developed. First we prove the tubular neighborhood version of Batchelor's theorem. This is simply a particular case of the general tubular neighborhood theorem, where the sub-supermanifold is the reduced manifold. The isomorphism obtained is a restriction of the exponential morphism of a connection, so the construction depends on the symmetric part of the connection. We are also able to upgrade the results to $\mani{G}$-equivariant versions using this geometric approach.

Second, we use the tubular neighborhood theorem to adapt the proof of Darboux-Moser-Weinstein and Weinstein's Lagrangian neighborhood theorems found in \cite{dasilvaLecturesSymplecticGeometry2008} to the super geometric setting. The super version of Weinstein's Lagrangian neighborhood theorem can derived from the normal form results founds in \cite{rothsteinStructureSupersymplecticSupermanifolds1991} and \cite{schwarzGeometryBatalinVilkoviskyQuantization1993} as separate proofs for even and odd symplectic supermanifolds, respectively. We give a single proof for both even and odd symplectic supermanifolds.

In \cite{cuecaDeformationsLagrangianNQsubmanifolds2024}, the authors define tubular neighborhoods for $\nat$-graded manifolds and prove $\nat$-graded versions of the Darboux-Moser-Weinstein and Weinstein's Lagrangian neighborhood theorems. A $\nat$-graded manifold can be seen as a supermanifold equipped with a subsheaf of super-algebras $\mani{P}_{\mani{M}} \subseteq \osh{\mani{M}}$ such that $\mani{P}_{\mani{M}}$ has a $\nat$-grading refining the $\inte_{2}$-grading of $\osh{\mani{M}}$. The super-functions in $\mani{P}_{\mani{M}}$ are polynomial, in the sense that $\mani{P}_{\mani{M}}$ is locally isomorphic to $\cinf_{\vesp{V}^{0}} \otimes \SSym{\real}{}{\vesp{V}^{\geq 1}}$ as sheaves of $\nat$-graded algebras, for some finite dimensional $\nat$-graded vector space $\vesp{V} = \bigoplus_{i=1}^{n} \vesp{V}^{i}$. An equivalent description sees $\nat$-graded manifolds as supermanifolds with an atlas of charts with polynomial ($\nat$-graded) transition maps. Their proofs rely explicitly in the $\nat$-graded structures, while our proofs only rely on the base $\inte_{2}$-graded nature of supermanifolds. The $\nat$-grading on a supermanifold is a refinement of the $\inte_{2}$-grading, so the functions become more rigid while the geometric arguments become simpler.

\subsection{Batchelor's Theorem and Equivariant version} \label{subsec-batchelor-tubular}

Associated to any supermanifold $\mani{M}$, there is a natural vector bundle $\mani{E} \to \red{\mani{M}}$ given by the odd tangent vectors $\mani{E} = (\te{}{\mani{M}}|_{\red{\mani{M}}})_{\bar{1}}$ over the reduced manifold. The supermanifold $\Pa \mani{E}$ naturally embeds as a sub-supermanifold $\Pa \mani{E} \mono \te{}{\mani{M}}|_{\red{\mani{M}}} \mono \te{}{\mani{M}}$. In tangent coordinates $(x,\dot{x}|\theta, \dot{\theta})$ it is given by $\dot{x}=0=\theta$. Now, seen as super-vector bundle $\Pa \mani{E} \to \red{\mani{M}}$, the embedding $\Pa \mani{E} \mono \te{}{\mani{M}}|_{\red{\mani{M}}}$ is complementary to $\te{}{\red{\mani{M}}}$, so it is a natural splitting of the normal bundle $\nbun{}{\red{\mani{M}}}$.
\[ \begin{tikzcd}
	0 \arrow{rr}{} && \te{}{\red{\mani{M}}} \arrow[hook]{rr}{} && \te{}{\mani{M}}|_{\red{\mani{M}}} \arrow{rr}{} && \nbun{}{\red{\mani{M}}} \arrow{rr}{} \arrow[hook, dashed, bend left=20]{ll}{\dst{\img \sigma = \Pa \mani{E}}} && 0
\end{tikzcd} \]
Given a connection $\nabla$ on $\mani{M}$, the bundle $\Pa \mani{E}$ is always contained in $\mani{U}_{\mani{M}}^{\nabla}$, so we can restrict the exponential map $\varphi = \exp_{\nabla}|_{\Pa \mani{E}} : \Pa \mani{E} \to \mani{M}$.

\begin{theo}[Batchelor's Theorem with Tubular Neighboorhoods] \label{theo-batchelor-tubular}
Let $\mani{M}$ be a supermanifold. Given a connection $\nabla$ on $\mani{M}$, the bundle $\Pa \mani{E}$ is a total tubular neighborhood of $\red{\mani{M}}$ with tubular map being the restriction of the exponential morphism $\exp_{\nabla}$ to $\Pa \mani{E}$ and defines a global tube.
\end{theo}

\begin{proof}
This is a special case of Prop. \ref{prop-tubular-neib-theo}. Putting $\mani{X} = \red{\mani{M}}$, we get open sub-supermanifolds $\mani{N}_{0} \subseteq \Pa \mani{E}$ and $\mani{M}_{0} \subseteq \mani{M}$, both containing $\red{\mani{M}}$, such that $\varphi$ sends $\mani{N}_{0}$ to $\mani{M}_{0}$ diffeomorphically. But the only \textit{open} sub-supermanifold containing the reduced manifold (the body) is the whole supermanifold, i.e., $\mani{N}_{0} = \Pa \mani{E}$ and $\mani{M}_{0}=\mani{M}$.
\end{proof}

Forgetting the references to tubular neighborhoods and keeping the isomorphism, the above result is a restatement of Batchelor's theorem using connections.

\begin{coro} \label{theo-batchelor-connec}
Let $\mani{M}$ be a supermanifold. Given a connection $\nabla$ on $\mani{M}$, the restriction of the exponential map $\exp_{\nabla}$ to $\Pa \mani{E}$ is an isomorphism $\Pa \mani{E} \simeq \mani{M}$.
\end{coro}

Together with the existence of connections (Proposition \ref{prop-existence-connections} or Props. \ref{prop-existence-metrics} and \ref{prop-existence-LC}), we arive at a proof of the classical statement of Batchelor's theorem (Theorem \ref{theo-batchelors}).

\begin{nb}
In \cite{koszulConnectionsSplittingsSupermanifolds1994}, an isomorphism $\mani{M} \to \Pa \mani{E}$ is defined by means of a splitting $\Gr{\mdl{J}}{\osh{\mani{M}}} \to \osh{\mani{M}}$, where $\Gr{\mdl{J}}{\osh{\mani{M}}}$ is the associated graded super-algebra sheaf of $\osh{\mani{M}}$ relative to the odd ideal $\mdl{J}$-adic filtration. Given a connection $\nabla$ on $\mani{M}$ such a splitting is obtained by defining an Euler-like vector field $H^{\nabla}$ on $\mani{M}$ that induces the $\nat$-grading of $\Pa \mani{E}$. Such vector field depends only on the (super)symmetric part of the connection. Comparing it to our construction, the geodesic super-spray $E^{\nabla}$ (and so $\exp_{\nabla}$) also only depends on the symmetric part of the connection. The precise relation between $H^{\nabla}$ and $\exp_{\nabla}$ will be explored elsewhere.
\end{nb}

Now, using the Equivariant Tubular Neighborhood Theorem (Prop. \ref{prop-equivariant-tub-nei-theo}), we get an equivariant version of Batchelors Theorem.

Let $\mani{G}$ be a Lie group and $(\mani{M},\alpha)$ be a $\mani{G}$-supermanifold. Since $\mani{G}$ acts as even transformations on $\mani{M}$, the reduced manifold $\red{\mani{M}}$ is invariant and its normal bundle sequence has a natural equivariant splitting $\Pa \mani{E}$.

\begin{theo}[Equivariant Batchelor's Theorem] \label{theo-equi-batchelor}
Let $\mani{G}$ be a Lie group and $(\mani{M},\alpha)$ be a $\mani{G}$-supermanifold. Given an invariant connection $\nabla$, the exponential morphism $\exp_{\nabla}$ restricts to an equivariant isomorphism $\Pa \mani{E} \to \mani{M}$.
\end{theo}

\begin{proof}
This is a particular case of Prop. \ref{prop-equivariant-tub-nei-theo}, however we don't need to ask for properness of the action since the invariant open sub-supermanifold on which the diffeomorphism is defined is already given, namely, $\Pa \mani{E}$ which is the whole normal bundle.
\end{proof}

\subsection{Lagrangian Neighborhoods} \label{subsec-lagrangian-neigh}

In this subsection, we provide the final set of applications in the context of normal forms for symplectic structures on supermanifolds.

\subsubsection{Differential Forms}

Let $\mani{M}$ be a supermanifold. We define the \defini{sheaf of differential forms} on $\mani{M}$ by
\begin{align*}
	\forma{\mani{M}}{} := \SExt{\osh{\mani{M}}}{}{\sht{\mani{M}}^{\vee}}
\end{align*}
which is sheaf of super antisymmetric $\osh{\mani{M}}$-algebras generated by the cotangent sheaf $\sht{\mani{M}}^{\vee}$. On a local chart, its sections have the form
\begin{align*}
	\sum_{K} \eta_{K}(q) \de q^{K} &= \sum_{I,J} \eta_{I,J}(x|\theta) \de x^{I} \de \theta^{J}\\
	&= \sum_{I,J} \eta_{I,J}(x|\theta) (\de x^{1})^{i_{1}} \cdots (\de x^{m})^{i_{m}} (\de \theta^{1})^{j_{1}} \cdots (\de \theta^{n})^{j_{n}}
\end{align*}
where $q=(x|\theta)$ are the coordinates of a chart $\mani{M}|_{U} \simeq \real^{m|n}$ and $\de x^{1},\dots,\de x^{m}, \de \theta^{1}, \dots, \de \theta^{n}$ is the corresponding local basis for $\sht{\mani{M}}^{\vee}$. The sum ranges over $I=(i_{1},\dots,i_{m}) \in \{0,1\}^{m}$, $J=(j_{1},\dots,j_{n}) \in \nat^{n}$ and $K=(I,J)$. The sheaf $\forma{\mani{M}}{}$ is naturally bigraded:
\begin{align*}
	\forma{\mani{M}}{} = \sum_{(\varepsilon,k) \in \inte_{2} \times \nat} (\forma{\mani{M}}{k})_{\varepsilon}
\end{align*}
where $(\forma{\mani{M}}{k})_{\varepsilon}$ is locally given by elements with the form
\begin{align*}
	f \de q^{i_{1}} \cdots \de q^{i_{k}}
\end{align*}
where $f \in \osh{\mani{M}}$ is (parity-)homogeneous and $\pari(f) + \pari(q^{i_{1}}) + \cdots \pari(q^{i_{k}}) = \varepsilon \in \inte_{2}$. We call the sections of $\forma{\mani{M}}{k} = (\forma{\mani{M}}{k})_{\bar{0}} \oplus (\forma{\mani{M}}{k})_{\bar{1}}$ by \defini{differential forms of degree $k$} or \defini{$k$-forms}. We can also say that $\forma{\mani{M}}{}$ is a sheaf of $\nat$-graded super $\osh{\mani{M}}$-algebras, where each homogeneous $\nat$-graded part $\forma{\mani{M}}{k}$ is a super $\osh{\mani{M}}$-module.

Notice that if $\mani{M}$ is an ordinary manifold, then $\forma{\mani{M}}{}$ is the usual sheaf of differential forms.

Given a morphism of supermanifolds $\varphi : \mani{M} \to \mani{N}$ we define the \defini{pullback of differential forms over $\varphi$} as the unique morphism $\varphi^{*} : \varphi^{*}\forma{\mani{N}}{} \to \forma{\mani{M}}{}$ of $(\inte_{2} \times \nat)$-graded $\osh{\mani{M}}$-algebras such that
\begin{align*}
	\varphi^{*}(f) = \varphi^{\sharp}(f) \quad \text{ and } \varphi^{*}(\de q'^{i}) = \sum_{j=1} \de q^{j} \frac{\del}{\del q^{j}} \varphi^{\sharp}(q'^{i})
\end{align*}
on charts $q=(x|\theta)$ of $\mani{M}$ and $q'=(y|\eta)$ on $\mani{N}$.

In general, if $\inclu : \mani{X} \mono \mani{M}$ is a sub-supermanifold, there is a restriction morphism $(\entry)|_{\mani{X}} : \inclu_{|\mani{X}|}^{-1}\forma{\mani{M}}{} \to \inclu^{*}\forma{\mani{M}}{}$, where
\begin{align*}
	\inclu^{*}\forma{\mani{M}}{} = \inclu_{|\mani{X}|}^{-1}(\forma{\mani{M}}{}/\mdl{I}_{\mani{X}}\forma{\mani{M}}{})
\end{align*}
and $\mdl{I}_{\mani{X}} \subseteq \osh{\mani{M}}$ is the sheaf of vanishing ideals of $\mani{X}$. If $\inclu : \red{\mani{M}} \mono \mani{M}$ is the inclusion of the reduced manifold, then the pullback sheaf
\begin{align} \label{eq-iso-formas-no-body}
	\inclu^{*}\forma{\mani{M}}{} = \forma{\mani{M}}{}/\mdl{J}_{\mani{M}} \forma{\mani{M}}{} \simeq \forma{\red{\mani{M}}}{} \otimes_{\cinf_{\red{\mani{M}}}} \Sym{\cinf_{\red{\mani{M}}}}{}{\Sect{}(\mani{E}^{*})}
\end{align}
is the tensor product of the usual sheaf of differential forms on $\red{\mani{M}}$ and the sheaf of polynomial functions on the bundle of odd directions $\mani{E} = (\te{}{\mani{M}}|_{\red{\mani{M}}})_{\bar{1}}$. The pullback morphism $\inclu^{*} : \inclu^{*}\forma{\mani{M}}{} \to \forma{\red{\mani{M}}}{}$ sends $\Sect{}(\mani{E}^{*})$ to zero, i.e., it can be seen as the quotient map
\begin{align*}
	\inclu^{*}\forma{\mani{M}}{} \to \inclu^{*}\forma{\mani{M}}{}/\Sect{}(\mani{E}^{*})\inclu^{*}\forma{\mani{M}}{}
\end{align*}
under the identification \eqref{eq-iso-formas-no-body}.

For a supermanifold $\mani{M}$, we define the \defini{exterior derivative} $\de : \forma{\mani{M}}{} \to \forma{\mani{M}}{}$ locally by
\begin{align*}
	\de \left( \sum_{K} f_{K} \de q^{K} \right) = \sum_{K} \sum_{i=1}^{m+n} \de q^{i} \frac{\del f_{K}}{\del q^{i}} \de q^{K}.
\end{align*}
If we only consider the $\nat$-grading by form degree, $\de$ is a degree $+1$ $\real$-derivation. It is not difficult to see that $\de^{2}=0$, so $\de : \forma{\mani{M}}{} \to \forma{\mani{M}}{}$ is a complex of sheaves, which we call the \defini{deRham complex of sheaves} over $\mani{M}$. The \defini{deRham complex} of $\mani{M}$ we define as the complex of global sections
\[ \begin{tikzcd}
	\osh{\mani{M}}(|\mani{M}|) = \forma{\mani{M}}{0}(|\mani{M}|) \arrow{r}{\dst{\de}} & \forma{\mani{M}}{1}(|\mani{M}|) \arrow{r}{\dst{\de}} & \cdots \arrow{r}{\dst{\de}} & \forma{\mani{M}}{m}(|\mani{M}|) \arrow{r}{\dst{\de}} & \cdots
\end{tikzcd} \]
We denote the corresponding cohomologies by $\coho{\forma{\mani{M}}{},\de}{}$, seen as a sheaf, and the cohomology space of global sections $\dRco{\mani{M}}{} := \coho{\forma{\mani{M}}{}(|\mani{M}|),\de}{}$. Notice that the first is a sheaf of $\nat$-graded super vector spaces, while the second is a $\nat$-graded super vector space.

\begin{prop}[Poincaré Lemma]
For any smooth supermanifold $\mani{M}$, the cohomology of the deRham complex of sheaves is
\begin{align*}
	\coho{\forma{\mani{M}}{},\de}{k} = \begin{cases}
		\csh{\real}{|\mani{M}|} & \text{ if } k=0\\
		0 & \text{ if } k>0.
	\end{cases}
\end{align*}
\end{prop}

\begin{proof}
Theorem 3.9 in \cite{nojaGeometryFormsSupermanifolds2023}.
\end{proof}

\begin{prop} \label{prop-dR-coho}
For any smooth supermanifold $\mani{M}$, the deRham cohomology $\dRco{\mani{M}}{}$ is quasi-isomorphic to the deRham cohomology $\dRco{\red{\mani{M}}}{}$ of the reduced manifold. In particular,
\begin{align*}
	\dRco{\mani{M}}{k} \simeq \dRco{\red{\mani{M}}}{k}
\end{align*}
for all $k \in \nat$.
\end{prop}

\begin{proof}
Theorem 3.11 in \cite{nojaGeometryFormsSupermanifolds2023}.
\end{proof}

\begin{nb}
On the reference \cite{nojaGeometryFormsSupermanifolds2023} a different convention is used when defining differential forms. The author defines $\forma{\mani{M}}{}$ as the sheaf $\SSym{\osh{\mani{M}}}{}{\Pa \sht{\mani{M}}^{\vee}}$. As commented before (equation \eqref{eq-super-sym-antisym}), these sheaves are isomorphic as $\osh{\mani{M}}$-modules but not as super-algebras. However, the same formula for the exterior derivative yields a degree $+1$ derivation on $\SSym{\osh{\mani{M}}}{}{\Pa \sht{\mani{M}}^{\vee}}$, such that our $(\forma{\mani{M}}{},\de)$ and $(\SSym{\osh{\mani{M}}}{}{\Pa \sht{\mani{M}}^{\vee}},\de)$ are isomorphic as \textit{complexes}.
\end{nb}

\subsubsection{Homotopy Operators}

Here, we simply adapt the construction of homotopy operators from isotopies found in \cite{meinrenkenLectureNotesUniversity} to the supergeometric context.

Let $\mani{Q}_{1}$ and $\mani{Q}_{2}$ be smooth supermanifolds and suppose we have two smooth homotopic morphisms $\varphi_{0},\varphi_{1} : \mani{Q}_{1} \to \mani{Q}_{2}$, i.e., there is some morphism $\varphi : [0,1] \times \mani{Q}_{1} \to \mani{Q}_{2}$ such that $\varphi \circ \iota_{0} = \varphi_{0}$ and $\varphi \circ \iota_{1} = \varphi_{1}$, where $\iota_{t} : \mani{Q}_{1} \simeq \{t\} \times \mani{Q}_{1} \mono [0,1] \times \mani{Q}_{1}$. We define the homotopy operator $\mdl{H}_{\varphi} : \forma{\mani{Q}_{2}}{k}(|\mani{Q}_{2}|) \to \forma{\mani{Q}_{1}}{k-1}(|\mani{Q}_{1}|)$, for each $k \in \nat$, globally by
\begin{align*}
	\mdl{H}_{\varphi}(\omega) := \int_{[0,1]} \varphi^{*}\omega.
\end{align*}
where $\varphi^{*}\omega \in \forma{[0,1] \times \mani{Q}_{1}}{k}([0,1] \times |\mani{Q}_{1}|)$ and $\int_{[0,1]} : \forma{[0,1] \times \mani{Q}_{1}}{k}([0,1] \times |\mani{Q}_{1}|) \to \forma{\mani{Q}_{1}}{k-1}(|\mani{Q}_{1}|)$ is the fiber integration. Locally, if $\omega = \sum_{I} \omega_{I} \de q_{2}^{I}$, where $|I|=k$, we have
\begin{align*}
	\int_{[0,1]} \varphi^{*}\omega = \sum_{i_{1} < \cdots < i_{k}} \sum_{j_{1},\dots,j_{k}} \int_{[0,1]} \varphi^{\sharp}(\omega_{i_{1}\cdots i_{k}}) \de z^{j_{1}} \frac{\del}{\del z^{j_{1}}} \varphi^{\sharp}(q_{2}^{i_{1}}) \cdots \de z^{j_{r}} \frac{\del}{\del z^{j_{k}}} \varphi^{\sharp}(q_{2}^{i_{k}})
\end{align*}
where $q_{2}$ are coordinates for $\mani{Q}_{2}$ and $z$ are coordinates for $[0,1] \times \mani{Q}_{1}$ with $z^{0}=t$ on $[0,1]$ and $z^{j}=q_{1}^{j}$ are coordinates for $\mani{Q}_{1}$. The map $\int_{[0,1]}$ eats $\de t$ and integrates the coefficient functions along the $t$ variable, while vanishing on forms that do not contain $\de t$ as a factor. It can be shown that

\begin{prop}
Let $\mani{Q}$ be a supermanifold. For any form $\beta$ on $[0,1] \times \mani{Q}$ we have
\begin{align*}
	\int_{[0,1]} \de \beta = \iota_{1}^{*}\beta - \iota_{0}^{*}\beta + \de \int_{[0,1]} \beta
\end{align*}
where $\iota_{t} : \mani{Q}_{1} \simeq \{t\} \times \mani{Q} \mono [0,1] \times \mani{Q}$ is the inclusion.
\end{prop}

\begin{proof}
If $\beta = \sum_{I} f_{I}(t,q) \de q^{I} + \sum_{J} g_{J}(t,q) \de t \de q^{J}$ we have
\begin{align*}
	\de \beta &= \sum_{I} \left( \de t \frac{\del f_{I}}{\del t} \de q^{I} + \sum_{i} \de q^{i} \frac{\del f_{I}}{\del q^{i}} \de q^{I} \right) + \sum_{J} \left( \de t \frac{\del g_{J}}{\del t} \de t \de q^{J} + \sum_{i} \de q^{i} \frac{\del g_{J}}{\del q^{i}} \de t \de q^{J} \right)\\
	&= \sum_{I} \left( \de t \frac{\del f_{I}}{\del t} \de q^{I} + \sum_{i} \de q^{i} \frac{\del f_{I}}{\del q^{i}} \de q^{I} \right) + \sum_{J} \left( \sum_{i} \de q^{i} \frac{\del g_{J}}{\del q^{i}} \de t \de q^{J} \right)\\
	&= \sum_{I} \de t \frac{\del f_{I}}{\del t} \de q^{I} + \sum_{i} \de q^{i} \frac{\del}{\del q^{i}} \left( \sum_{I} f_{I} \de q^{I} + \sum_{J} g_{J} \de t \de q^{J} \right).
\end{align*}
Now, for any $t \in [0,1]$ we have $\iota_{t}^{*}\beta = \sum_{I} \iota_{t}^{\sharp}(f_{I}) \de q^{I}$ because $\iota_{t}^{*}$ vanishes on $\de t \de q^{J}$. Integrating, the factors without $\de t$ vanish so we end up with.
\begin{align*}
	\int_{[0,1]} \de \beta &= \int_{[0,1]} \sum_{I} \de t \frac{\del f_{I}}{\del t} \de q^{I} + \int_{[0,1]} \sum_{i} \de q^{i} \frac{\del}{\del q^{i}} \sum_{J} g_{J} \de t \de q^{J}\\
	&= \sum_{I} \int_{[0,1]} \de t \frac{\del f_{I}}{\del t} \de q^{I} + \sum_{i} \de q^{i} \frac{\del}{\del q^{i}} \int_{[0,1]} \sum_{J} g_{J} \de t \de q^{J}\\
	&= \sum_{I} (\iota_{1}^{\sharp}(f_{I}) - \iota_{0}^{\sharp}(f_{I})) \de q^{I} + \de \int_{[0,1]} \beta\\
	\int_{[0,1]} \de \beta &= \iota_{1}^{*}\beta - \iota_{0}^{*}\beta + \de \int_{[0,1]} \beta.
\end{align*}
\end{proof}

Now, suppose $\varphi : [0,1] \times \mani{Q}_{1} \to \mani{Q}_{2}$ is a smooth homotopy of supermanifolds. The above result implies that
\begin{align*}
	\de \circ \mdl{H}_{\varphi} - \mdl{H}_{\varphi} \circ \de = \varphi_{1}^{*} - \varphi_{0}^{*} : \forma{\mani{Q}_{2}}{k}(|\mani{Q}_{2}|) \to \forma{\mani{Q}_{1}}{k}(|\mani{Q}_{1}|)
\end{align*}
for each $k \in \nat$. In particular, if $\omega \in \forma{\mani{Q}_{2}}{}(|\mani{Q}_{2}|)$ is closed, we have
\begin{align*}
	\varphi_{1}^{*}\omega - \varphi_{0}^{*}\omega = \de \mdl{H}_{\varphi}(\omega),
\end{align*}
so $\varphi_{0}^{*}$ and $\varphi_{1}^{*}$ induce the same map on deRham cohomology.

\begin{prop} \label{prop-homotopy-formula}
Let $\mani{E} \to \mani{X}$ be a super vector bundle. If $\omega \in \forma{\mani{E}}{k}(|\mani{E}|)$ is closed and $\zero_{\mani{X}}^{*}\omega=0$, then there is some $\mu \in \forma{\mani{E}}{k-1}(|\mani{E}|)$ such that $\de \mu = \omega$ and $\mu|_{0_{\mani{X}}}=0$.
\end{prop}

\begin{proof}
Let $\varphi : [0,1] \times \mani{E} \to \mani{E}$ be the linear scaling on fibers, i.e.,
\begin{align*}
	\varphi^{\sharp}(f)(t,v,e) = f(v,te)
\end{align*}
on trivialising charts $v : \mani{X}|_{U} \simeq \vesp{V}$ and $(v,e) : \mani{E}|_{|\pi|^{-1}(U)} \simeq \vesp{V} \times \vesp{E}$. Now, $\varphi \circ \iota_{1} = \id_{\mani{E}}$ while $\varphi \circ \iota_{0} = \zero_{\mani{X}} \circ \pi$, i.e., $\varphi$ is a smooth homotopy between $\zero_{\mani{X}} \circ \pi$ and $\id_{\mani{E}}$.

Since $\omega$ is closed and $\zero_{\mani{X}}^{*}\omega=0$, $\mu := \mdl{H}_{\varphi}(\omega)$ satisfies
\begin{align*}
	\omega = \omega - \pi^{*} \zero_{\mani{X}}^{*} \omega = \varphi_{1}^{*}\omega - \varphi_{0}^{*}\omega = \de \mu.
\end{align*}
To finish, $\mu|_{0_{\mani{X}}}=0$ since $\varphi$ fixes the zero section.
\end{proof}

\subsubsection{Super Darboux-Moser-Weinstein Theorem}

Let $\mani{M}$ be a supermanifold. A \defini{symplectic form} on $\mani{M}$ is closed non-degenerate $2$-form $\omega \in \forma{\mani{M}}{2}$. Then the pair $(\mani{M},\omega)$ is called a \defini{symplectic supermanifold}. We say that $(\mani{M},\omega)$ is an \defini{even/odd symplectic supermanifold} if $\omega$ is even/odd. Homogeneous symplectic supermanifolds have some dimensional constraints:
\begin{itemize}
	\item if $(\mani{M},\omega)$ is even, then $\red{\omega}$ is an ordinary symplectic form on $\red{\mani{M}}$, while $\omega$ restricts to a general non-degenerate symmetric form on $\te{}{\mani{M}}_{\bar{1}}$. If $\sdim \mani{M} = m|n$, this implies that $m \in \nat$ must be even while $n \in \nat$ is arbitrary.
	\item if $(\mani{M},\omega)$ is odd, then $\omega$ induces an odd linear isomorphism $\te{}{\mani{M}} \to \cote{}{\mani{M}}$, i.e., two isomorphisms $\te{}{\mani{M}}_{\bar{0}} \simeq \cote{}{\mani{M}}_{\bar{1}}$ and $\te{}{\mani{M}}_{\bar{1}} \simeq \cote{}{\mani{M}}_{\bar{0}}$. This implies that $\sdim \mani{M} = m | m$ for some $m \in \nat$.
\end{itemize}

Let $(\mani{M},\omega_{\mani{M}})$ and $(\mani{N},\omega_{\mani{N}})$ be two symplectic supermanifolds. A \defini{symplectomorphism} $\varphi : (\mani{M},\omega_{\mani{M}}) \to (\mani{N},\omega_{\mani{N}})$ is a morphism $\varphi : \mani{M} \to \mani{N}$ such that $\varphi^{*}\omega_{\mani{N}} = \omega_{\mani{M}}$.

\begin{theo}[Super Darboux-Moser-Weinstein] \label{theo-d-m-w}
Let $\mani{M}$ be a supermanifold and $\mani{X} \subseteq \mani{M}$ a sub-supermanifold. Let $\omega_{0}$ and $\omega_{1}$ be homogeneous symplectic forms with the same parity on $\mani{M}$. If $\omega_{0}|_{\mani{X}} = \omega_{1}|_{\mani{X}}$, then there are open sub-supermanifolds $\mani{U}_{0},\mani{U}_{1} \subseteq \mani{M}$ such that $\mani{X} \subseteq \mani{U}_{0} \cap \mani{U}_{1}$ and a diffeomorphism $\psi : \mani{U}_{0} \to \mani{U}_{1}$ such that
\[ \begin{tikzcd}
	\mani{U}_{0} \arrow{rr}{\dst{\psi}} & & \mani{U}_{1}\\
	& &\\
	& \mani{X} \arrow{luu}{\dst{\inclu}} \arrow[swap]{ruu}{\dst{\inclu}} &
\end{tikzcd} \]
commutes and $\psi^{*}\omega_{1}=\omega_{0}$.
\end{theo}

\begin{proof}
Following the proof of Theorem 7.4 in \cite{dasilvaLecturesSymplecticGeometry2008}, we adapt the arguments to supermanifolds.

(1) Pick a total tubular neighborhood $\pi : \mani{N} \to \mani{X}$, $\varphi : \mani{N} \simeq \mani{M}_{0} \subseteq \mani{M}$. Now, the $2$-form $\omega_{1} - \omega_{0}$ is closed on $\mani{M}_{0}$ and $(\omega_{1} - \omega_{0})|_{\mani{X}} = 0$, which implies $\inclu_{\mani{X}}(\omega_{1}-\omega_{0})=0$. Pulling these forms to $\mani{N}$ using $\varphi$, by Prop. \ref{prop-homotopy-formula}, there is some $1$-form $\mu'$ on $\mani{N}$ such that $\varphi^{*}\omega_{1} - \varphi^{*}\omega_{0} = \de \mu'$ and $\mu'|_{0_{\mani{X}}}=0$. Setting $\mu = (\varphi^{-1})^{*}\mu'$ we get $\omega_{1} - \omega_{0} = \de \mu$ and $\mu|_{\mani{X}}=0$ on $\mani{M}_{0}$.

(2) For each $s \in [0,1]$, consider the closed $2$-form $\omega_{s} := (1-s) \omega_{0} + s \omega_{1} = \omega_{0} + s \de \mu$ on $\mani{M}_{0}$. Since the non-degeneracy of $\omega_{s}$ comes the non-degeneracy of determinants of matrices of smooth functions on $\red{\mani{M}_{0}}$ (Lemma 3.6.1 in \cite{varadarajanSupersymmetryMathematiciansIntroduction2004}), we can find smaller open $\mani{M}_{1} \subseteq \mani{M}_{0}$ around $\mani{X}$ such that $\omega_{s}$ is symplectic on $\mani{M}_{1}$ for all $s \in [0,1]$.

(3) On $\mani{M}_{1}$, since $\omega_{s}$ is symplectic for each $s \in [0,1]$, there is an unique even vector field $X_{s} \in \sht{\mani{M}_{1}}$ such that $\iota_{X_{s}} \omega_{s} = -\mu$. If $\omega_{s}$ are even, then $\mu$ is even and so are $X_{s}$. If $\omega_{s}$ is odd, then $\mu$ is odd and $X_{s}$ is even. Either way, the vector fields $X_{s}$ are even. The local expressions for $\omega_{s}$ have coefficients that depend smoothly on the parameter $s \in [0,1]$, so the family of vector fields $\{X_{s}\}_{s \in [0,1]}$ is smooth, as defined in Subsection \ref{subsubsec-td-vec-isoto}. Then there is a unique time-dependent vector field $X$ on $[0,1] \times \mani{M}_{1}$ such that $X|_{s}=X_{s}$ for all $s \in [0,1]$. Notice that $X|_{[0,1] \times \mani{X}} = 0$ since $\mu|_{\mani{X}}=0$.

(4) Let $\Psi : [0,1] \times \mani{U}_{0} \to \mani{M}_{1}$ be the local isotopy induced by $X$. Since $X|_{[0,1] \times \mani{X}} = 0$, by Prop. \ref{prop-isotopy-up-to-1} we have $\mani{X} \subseteq \mani{U}_{0}$. For all $s \in [0,1]$ we have that $\Psi^{s}$ restricts to the identity on $\mani{X}$, so $\img \Psi^{s}$ contains $\mani{X}$. Now the setup to Moser's trick is done. For all $s_{0} \in [0,1]$ we have
\begin{align*}
	\at{\frac{\de}{\de s} \left[ (\Psi^{s})^{*}\omega_{s} \right]}{s=s_{0}} &= (\Psi^{s_{0}})^{*} \left[ \at{\left( \frac{\de}{\de s}\omega_{s} \right)}{s=s_{0}} + \dlie{X_{s_{0}}} \omega_{s_{0}} \right]\\
	&= (\Psi^{s})^{*} \left[ \de \mu + \de (\iota_{X_{s_{0}}} \omega_{s_{0}}) \right]\\
	&= (\Psi^{s})^{*} \left[ \de (\mu + \iota_{X_{s_{0}}} \omega_{s_{0}}) \right]\\
	&= (\Psi^{s})^{*} \left[ \de (\mu - \mu) \right]\\
	&= 0.
\end{align*}
This implies that $(\Psi^{s})^{*}\omega_{s}$ is constant and equal to $\omega_{0}$, since $\Psi^{0}=\id_{\mani{U}_{0}}$. In particular, $(\Psi^{1})^{*}\omega_{1} = \omega_{0}$. So we set $\psi := \Psi^{1}$ and $\mani{U}_{1} = \img \psi$ and the proof is done.
\end{proof}

\subsubsection{Super Weinstein's Lagrangian Neighborhood Theorem}

Let $\mani{E} \to \mani{X}$ be a super vector bundle and denote by $\SSect{}(\mani{E})$ the sheaf of super sections of $\mani{E}$, which is a super-$\osh{\mani{X}}$-module. Explicitly, this is the sheaf on $|\mani{X}|$ that assigns to an open $U$ the set
\begin{align*}
	\SSect{U}(\mani{E}) := \Big\{ s \in \Hom{\catSMan}{\mani{X}|_{U}}{(\mani{E} \oplus \Pa \mani{E})|_{|\pi|^{-1}(U)}} \; \Big| \; \pi \circ s = \id_{\mani{X}|_{U}} \Big\}
\end{align*}
of section morphisms of the super vector bundle $\pi : \mani{E} \oplus \Pa \mani{E} \to \mani{X}$. The assignment $\mani{E} \mapsto \SSect{}(\mani{E})$ is an equivalence of categories from super vector bundles over $\mani{X}$ to locally free finite dimensional $\osh{\mani{X}}$-modules.

Given $\omega \in \SExt{\osh{\mani{X}}}{k}{\SSect{}(\mani{E})^{\vee}}$ for $k>0$, there corresponds uniquely a multi-$\osh{\mani{X}}$-linear map of sheaves $\underline{\omega} : \SSect{}(\mani{E})^{k} \to \osh{\mani{X}}$ that is super antisymmetric. If $k=2$, then $\underline{\omega} : \SSect{}(\mani{E}) \times \SSect{}(\mani{E}) \to \osh{\mani{X}}$ also corresponds uniquely to an $\osh{\mani{X}}$-linear map $\underline{\omega}^{\flat} : \SSect{}(\mani{E}) \to \SSect{}(\mani{E})^{\vee}$, where $\SSect{}(\mani{E})^{\vee} = \SHom{\osh{\mani{X}}}{}{\SSect{}(\mani{E})}{\osh{\mani{X}}}$ is the dual module. We say that $\omega \SExt{\osh{\mani{X}}}{2}{\SSect{}(\mani{E})^{\vee}}$ is \defini{non-degenerate} if $\underline{\omega}^{\flat}$ is an isomorphism. Notice that $\underline{\omega}^{\flat}$ corresponds to the morphism $\omega^{\flat} : \mani{E} \to \mani{E}^{*}$ under the bundle-module correspondence.

We define a \defini{symplectic super vector bundle} as a pair $(\mani{E},\omega)$ where $\mani{E} \to \mani{X}$ is a super vector bundle and $\omega \in \SExt{\osh{\mani{X}}}{2}{\SSect{}(\mani{E})^{\vee}}$ is non-degenerate. Given two symplectic vector bundles $(\mani{E}_{i},\omega_{i}) \to \mani{X}$, $i=1,2$, we say that a morphism of vector bundles $\psi : \mani{E}_{1} \to \mani{E}_{2}$ is \defini{symplectic} if $\SExt{\osh{\mani{X}}}{2}{\underline{\psi}^{\vee}}(\omega_{2}) = \omega_{1}$, where $\underline{\psi} : \SSect{}(\mani{E}_{1}) \to \SSect{}(\mani{E}_{2})$ is the corresponding $\osh{\mani{X}}$-linear map. Explicitly, $\SExt{\osh{\mani{X}}}{2}{\underline{\psi}^{\vee}}(\omega_{2})(v,u) = \omega_{2}(\underline{\psi}(v),\underline{\psi}(u))$ for sections $v,u \in \SSect{}(\mani{E}_{1})$.

If $(\mani{M},\omega)$ is a symplectic supermanifold, then $(\te{}{\mani{M}},\omega)$ is a symplectic super vector bundle. Given a symplectic diffeomorphism $\varphi : (\mani{M}_{1},\omega_{1}) \to (\mani{M}_{2},\omega_{2})$ the tangent morphism $\te{}{\varphi} : \te{}{\mani{M}_{1}} \to \varphi^{*}\te{}{\mani{M}_{2}}$ is a symplectic isomorphism.

Let $(\mani{M},\omega)$ be a symplectic supermanifold. A sub-supermanifold $\mani{X} \subseteq \mani{M}$ is called \defini{isotropic} if $\inclu_{\mani{X}}^{*}\omega = 0$, where $\inclu_{\mani{X}} : \mani{X} \mono \mani{M}$ is the inclusion morphism. A \defini{Lagrangian sub-supermanifold} $\mani{L} \subseteq \mani{M}$ is an isotropic sub-supermanifold that is maximal among isotropic sub-supermanifolds.

\begin{theo}[Super Weinstein's Lagrangian Neighborhood Theorem] \label{theo-lag-neigh}
Let $(\mani{M},\omega)$ be an even (resp. odd) symplectic supermanifold. Given a Lagrangian sub-supermanifold $\mani{L} \subseteq \mani{M}$, there are open sub-supermanifolds $\mani{U} \subseteq \cote{}{\mani{L}}$ (resp. $\mani{U} \subseteq \Pa \cote{}{\mani{L}}$), $\mani{V} \subseteq \mani{M}$ and a diffeomorphism $\psi : \mani{U} \to \mani{V}$ such that $0_{\mani{L}} \subseteq \mani{U}$, $\mani{L} \subseteq \mani{V}$, the diagram
\[ \begin{tikzcd}
	\mani{U} \arrow{rr}{\dst{\psi}} && \mani{V}\\
	&& \\
	& \mani{L} \arrow{luu}{\dst{\zero_{\mani{L}}}} \arrow{ruu}[swap]{\dst{\inclu_{\mani{L}}}} & 
\end{tikzcd} \]
commutes and $\psi^{*}\omega = \omega_{0}$ is the canonical symplectic form on $\cote{}{\mani{L}}$ (resp. $\Pa \cote{}{\mani{L}}$).
\end{theo}

\begin{proof}
Let $(\mani{M},\omega)$ be an even symplectic supermanifold. Given a Lagrangian sub-supermanifold $\mani{L} \subseteq \mani{M}$ we have two exact sequences of super vector bundles
\[ \begin{tikzcd}
	0 \arrow{rr}{} && \te{}{\mani{L}} \arrow{d}{\dst{\omega^{\flat}}} \arrow[hook]{rr}{\dst{\inclu}} && \te{}{\mani{M}}|_{\mani{L}} \arrow{d}{\dst{\omega^{\flat}}} \arrow[two heads]{rr}{} && \nbun{}{\mani{L}} \arrow[dashed]{d}{} \arrow{rr}{} && 0\\
	0 \arrow{rr}{} && \te{}{\mani{L}}^{0} \arrow[hook]{rr}{\dst{\inclu}} && \cote{}{\mani{M}}|_{\mani{L}} \arrow[two heads]{rr}{} && \cote{}{\mani{L}} \arrow[dashed, bend left=30]{ll}{\dst{\sigma}} \arrow{rr}{} && 0
\end{tikzcd} \]
The symplectic form $\omega$ induces an isomorphism $\omega^{\flat} : \te{}{\mani{M}} \to \cote{}{\mani{M}}$ and since $\mani{L}$ is Lagrangian, $\omega^{\flat}$ sends $\te{}{\mani{L}}$ to its annihilator bundle $\te{}{\mani{L}}^{0} \subseteq \cote{}{\mani{M}}|_{\mani{L}}$. This induces a unique isomorphism $\nbun{}{\mani{L}} \simeq \cote{}{\mani{L}}$. As usual, both sequences are split, since supermanifolds admit partitions of unity, and we can choose splittings that preserve commutativity of the diagrams. By Prop. \ref{prop-tubular-neib-theo}, any super vector bundle $\mani{N}$ isomorphic to $\nbun{}{\mani{L}}$ admits a tubular map $\varphi : \mani{N}_{0} \subseteq \mani{N} \to \mani{M}_{0} \subseteq \mani{M}$ making it into a tubular neighborhood of $\mani{L}$.

We set $\mani{N} := \cote{}{\mani{L}}$ and suppose that the tubular map $\varphi : \cote{}{\mani{L}} \to \mani{M}_{0} \subseteq \mani{M}$ is total. Now we have two even symplectic forms on $\cote{}{\mani{L}}$; $\omega_{1}:=(\varphi^{-1})^{*}\omega$ and the restriction of the canonical symplectic form $\omega_{0}$ of $\cote{}{\mani{L}}$. Since $\varphi$ sends the zero section $0_{\mani{L}}$ to $\mani{L}$, $0_{\mani{L}}$ is Lagrangian for $\omega_{1}$. On the other hand, $0_{\mani{L}}$ is automatically Lagrangian for $\omega_{0}$.

We notice that, by construction, the tangent morphism $\te{}{\varphi} : \te{}{\cote{}{\mani{L}}} \to \te{}{\mani{M}_{0}}$ restricts to
\begin{align*}
	\psi := \inclu_{\te{}{\mani{L}}} + (\omega^{\flat})^{-1} \circ \sigma : \te{}{\cote{}{\mani{L}}}|_{0_{\mani{L}}} = \te{}{\mani{L}} \oplus \cote{}{\mani{L}} \to \te{}{\mani{M}_{0}}|_{\mani{L}}
\end{align*}
over $\mani{L}$. Noticing that $\psi$ is a symplectic morphism of vector bundles
\begin{align*}
	(\te{}{\cote{}{\mani{L}}}|_{0_{\mani{L}}},\omega_{0}|_{0_{\mani{L}}}) \simeq (\te{}{\mani{M}_{0}}|_{\mani{L}},\omega|_{\mani{L}}),
\end{align*}
we conclude that
\begin{align*}
	\omega_{1}|_{0_{\mani{L}}}=((\varphi^{-1})^{*}\omega)|_{0_{\mani{L}}} = (\psi^{-1})^{*}(\omega|_{\mani{L}})=\omega_{0}|_{0_{\mani{L}}}.
\end{align*}
By the Super Darboux-Moser-Weinstein Theorem \ref{theo-d-m-w}, there are open sub-supermanifolds $\mani{U}_{0},\mani{U}_{1} \subseteq \cote{}{\mani{L}}$ and a diffeomorphism $\eta : \mani{U}_{0} \to \mani{U}_{1}$ that is a symplectomorphism $(\mani{U}_{0},\omega_{0}) \to (\mani{U}_{1},\omega_{1})$. Setting $\mani{U}:=\mani{U}_{0}$, $\psi := \varphi \circ \eta$ and $\mani{V} = \img \psi$ we conclude the proof for the even case.

If $\omega$ is odd, then the isomorphism $\omega^{\flat} : \te{}{\mani{M}} \to \Pa \cote{}{\mani{M}}$ induces an isomorphism $\nbun{}{\mani{L}} \simeq \Pa \cote{}{\mani{L}}$ and everything else follows \textit{mutatis mutandis}.
\end{proof}

This result gives a geometric description which is valid for both even and odd symplectic structures and which aligns the super case with the ordinary symplectic geometric methods based on tubular neighborhoods. An equivariant version of this result can be obtained by having a Lie group act properly and symplectically on all supermanifolds and requiring all morphisms to be equivariant.

\section*{Acknowledgements}

This study was financed in part by the Coordenação de Aperfeiçoamento de Pessoal de Nível Superior - Brasil (CAPES) - Finance Code 001, and in part by Fundação Carlos Chagas Filho de Amparo à Pesquisa do Estado do Rio de Janeiro (FAPERJ) – Process number E-26/201.669/2025. The author would like to thank Alejandro Cabrera for the seed idea of this work and to Luiz F. A. Campos, Alexey Sharapov and Elizaveta Vishnyakova for fruitful conversations related to it.

\printbibliography

\end{document}